\documentclass[a4paper]{amsart}

\usepackage{mathtools}
\usepackage[textwidth=432pt,textheight=666pt,centering]{geometry}
\usepackage{microtype}
\usepackage{quiver}
\usepackage{enumitem}
\usepackage{needspace}
\usetikzlibrary{decorations.pathreplacing,fit}
\definecolor{linkgreen}{RGB}{35,110,52}
\usepackage[colorlinks=true,allcolors=linkgreen]{hyperref}

\newcommand{\leanbadge}[1]{%
  \leavevmode\unskip\nobreak\hfill
  \href{#1}{%
    \textcolor{linkgreen}{\normalfont\sffamily\bfseries\small Lean~4}}%
  \par\nobreak\noindent\ignorespaces
}

\numberwithin{equation}{section}
\newtheorem{theorem}{Theorem}[section]
\newtheorem{proposition}[theorem]{Proposition}
\newtheorem{lemma}[theorem]{Lemma}
\newtheorem{corollary}[theorem]{Corollary}
\newtheorem{maintheorem}{Theorem}

\theoremstyle{definition}

\DeclareMathOperator{\im}{\mathsf{Im}}
\DeclareMathOperator{\coker}{\mathsf{Coker}}
\DeclareMathOperator{\Ker}{\mathsf{Ker}}

\title[On the hidden life of solvable groups]
{On the hidden life of solvable groups}

\author{Vasily Ionin}
\address{Saint Petersburg Department of Steklov Mathematical Institute\\
27 Fontanka, St.~Petersburg, 191023, Russia}
\email{ionin.code@gmail.com}

\author{Roman Mikhailov}
\address{Saint Petersburg State University\\
7--9 Universitetskaya Embankment, St.~Petersburg, 199034, Russia}


\begin{document}

\raggedbottom
\begin{abstract}
The $H\mathbb Z$-length of a polycyclic group is determined by its
abstract pronilpotent completion and is strictly less than $\omega+\omega$.
Among two-generated solvable groups of derived length three,
$H\mathbb Z$-length has no countable upper bound.
\end{abstract}
\maketitle

\section{Introduction}\label{sec:introduction}

The length of Bousfield's integral homological localization tower is
the first ordinal at which the transfinite lower central series of the
localized group becomes trivial. Even when the original group is solvable,
this series can be intricate. To trace it, we use homological algebra to
compute successive quotients and explicit group constructions to show how
far the series can extend. Beyond $\omega$, the first limit ordinal, lies
the hidden life of solvable groups that we explore here.

Write $H_i(G)=H_i(G;\mathbb Z)$.
A homomorphism $G\to H$ is an \emph{$H\mathbb Z$-map} if it induces
an isomorphism on $H_1$ and an epimorphism on $H_2$.
A group $K$ is \emph{$H\mathbb Z$-local} if every $H\mathbb Z$-map
$f\colon G\to H$ induces a bijection
$f^*\colon\operatorname{Hom}(H,K)\to\operatorname{Hom}(G,K)$.
Bousfield's integral homological localization is an $H\mathbb Z$-map
$\eta_G\colon G\to LG$ with
$H\mathbb Z$-local target~\cite{bousfield1975,bousfield1977}.
These properties characterize it up to a unique isomorphism under $G$.
An algebraic characterization of local groups by uniquely solvable
systems of equations is given in~\cite{dfos}.

For a group $G$, set $\gamma_1G=G$ and define its transfinite lower
central series by
\begin{equation*}
 \gamma_{\alpha+1}G=[\gamma_\alpha G,G],\qquad
 \gamma_\lambda G=\bigcap_{1\le\alpha<\lambda}\gamma_\alpha G
\end{equation*}
for $\alpha\ge1$ and each nonzero limit ordinal $\lambda$.
Bousfield proved that $LG$ is transfinitely nilpotent~\cite{bousfield1977}.
The $H\mathbb Z$-length and the stages of the localization tower are
\begin{equation*}
 \ell_{H\mathbb Z}(G)=\min\{\alpha\ge1\mid\gamma_\alpha(LG)=1\},
 \qquad L_\alpha G=LG/\gamma_\alpha(LG).
\end{equation*}
For finitely generated $G$, the $\omega$-stage is the integral
pronilpotent completion~\cite[Proposition~3.14]{bousfield1977}:
\begin{equation*}
 L_\omega G\cong\widehat G=\varprojlim_{n\ge1}G/\gamma_nG.
\end{equation*}
The next stage is a central extension with kernel
\begin{equation*}
 \Ker(L_{\omega+1}G\to\widehat G)
 \cong\coker\bigl(H_2(G)\longrightarrow H_2(\widehat G)\bigr);
\end{equation*}
see~\cite[Proposition~2.13]{im2018}.
Thus the stages beyond the pronilpotent completion involve homology.

Nilpotent groups have finite $H\mathbb Z$-length.
Bousfield~\cite{bousfield1977} proved that the Klein bottle group has
$H\mathbb Z$-length greater than $\omega$.
He deduced the same bound for every noncyclic free group $F$.
The sharper estimate
\[
 \ell_{H\mathbb Z}(F)\ge\omega+2,\qquad\operatorname{rank}F\ge2,
\]
follows from~\cite[Theorem~7.2]{im2018}.
For $HR$-localization, the bound in~\cite[Theorem~7.4]{im2023} is
\[
 \ell_{HR}(F)\ge\omega+\omega,\qquad
 R\subseteq\mathbb Q,\quad\operatorname{rank}F\ge2.
\]
The proof uses homogeneous components of polynomial functors over
$\mathbb Q$ to control differentials in the homology spectral sequences
of successive central extensions.

For metabelian groups $M\rtimes\mathbb Z$ with $M$ a tame
$\mathbb Z[\mathbb Z]$-module, sufficient conditions for the upper
bounds $\omega$ and $\omega+1$ are given in~\cite[Theorem~5.6]{im2018}.
The polycyclic example $\mathbb Z^2\rtimes\mathbb Z$
in~\cite[Theorem~5.5]{im2018} has length at least $\omega+2$.
The same paper conjectures that $M\rtimes\mathbb Z$ has length strictly
less than $\omega+\omega$ for every such $M$.
Here tameness is equivalent to finite presentability of
$M\rtimes\mathbb Z$~\cite{bieri_strebel}.

\subsection{Overview of results}

Our first result shows that the $H\mathbb Z$-length of a polycyclic
group is determined by its abstract pronilpotent completion.

\begin{maintheorem}[Theorem~\ref{pc:invariance}]\label{intro:main-invariance}
\leanbadge{https://github.com/madoka-wizard/hidden-life-of-solvable-groups/blob/e618e4cc4b79c93e88c34552cc8fd566afd3d2a2/HZFormalization/MainResults.lean\#L16-L20}
Let $G$ and $H$ be polycyclic groups such that their pronilpotent
completions are isomorphic as abstract groups. Then
\[
 \ell_{H\mathbb Z}(G)=\ell_{H\mathbb Z}(H).
\]
\end{maintheorem}

This gives a homological instance of a theme in Baumslag's
work~\cite{baumslag1967,baumslag2005,bmo}:
which properties of a group are preserved, within a specified class,
when its lower central quotients are unchanged?
Suppose a homomorphism $f\colon G\to H$ induces isomorphisms
\begin{equation}\label{intro:para}
 f_*\colon G/\gamma_n(G)\xrightarrow{\ \cong\ }H/\gamma_n(H),
 \qquad n\ge1.
\end{equation}
Taking inverse limits identifies the pronilpotent completions.
Theorem~\ref{intro:main-invariance} therefore shows that such a
homomorphism preserves $H\mathbb Z$-length between polycyclic groups.
By Stallings' theorem~\cite{stallings}, every $H\mathbb Z$-map satisfies
\eqref{intro:para}.
In Baumslag's terminology, $H$ is \emph{para-$G$} if a homomorphism
satisfying~\eqref{intro:para} exists; the groups are
\emph{para-equivalent} if each is para the other.
Thus $H\mathbb Z$-length is an invariant of para-equivalence among
polycyclic groups.

We next give a uniform bound for polycyclic groups, independent of
the number of generators and the derived length.

\begin{maintheorem}[Theorem~\ref{pc:bound}]\label{intro:main-bound}
\leanbadge{https://github.com/madoka-wizard/hidden-life-of-solvable-groups/blob/e618e4cc4b79c93e88c34552cc8fd566afd3d2a2/HZFormalization/MainResults.lean\#L24-L26}
For every polycyclic group $G$,
\[
 \ell_{H\mathbb Z}(G)<\omega+\omega.
\]
\end{maintheorem}

This bound is sharp: in Proposition~\ref{pc:jordan-length} we construct
a family of groups $G_k$ with
\[
 \ell_{H\mathbb Z}(G_k)=\omega+2k-1,\quad k\ge1.
\]

For finitely generated solvable groups, there is no countable uniform
bound, already at derived length three.

\begin{maintheorem}[Theorem~\ref{thm:two-generated-solvable}]
\label{intro:main-unbounded}
\leanbadge{https://github.com/madoka-wizard/hidden-life-of-solvable-groups/blob/e618e4cc4b79c93e88c34552cc8fd566afd3d2a2/HZFormalization/MainResults.lean\#L30-L34}
For every countable ordinal $\beta$, there exists a two-generated
solvable group $G_\beta$ of derived length three such that
\[
 \ell_{H\mathbb Z}(G_\beta)>\beta.
\]
\end{maintheorem}

If finite generation is not required, there is no countable upper
bound for the $H\mathbb Z$-length even among metabelian groups;
see Theorem~\ref{thm:unbounded-lengths}.

\subsection{Topological applications}

Applied to fundamental groups, the theory developed here yields
transfinite invariants of manifolds up to integral homology cobordism.
Let $M$ and $N$ be closed connected oriented smooth $4$-manifolds.
An integral homology cobordism between them is a compact oriented
$5$-manifold $W$ with $\partial W=M\sqcup(-N)$ such that both boundary
inclusions induce integral homology isomorphisms.
These inclusions also induce isomorphisms on $H_1$ and epimorphisms on
$H_2$ of fundamental groups, since the classifying map of a connected
space is surjective on $H_2$.
Thus $\pi_1M\to\pi_1W\leftarrow\pi_1N$ consists of $H\mathbb Z$-maps.
Applying Bousfield localization and taking lower central quotients
gives, for every ordinal $\alpha\ge1$,
\[
 L_\alpha\pi_1M\cong L_\alpha\pi_1W\cong L_\alpha\pi_1N.
\]
Consequently a difference at any one stage obstructs integral homology
cobordism. We ask how late the first such difference can occur in
dimension four.

Stallings' theorem gives the finite-stage invariants~\cite{stallings}.
The integral Bousfield--Kan completion of $BG$ has fundamental group
$\mathbb Z_\infty G=\pi_1((BG)^\wedge_{\mathbb Z})$.
This invariant distinguishes certain closed $3$-manifolds with the same pronilpotent
completion~\cite{im2021-completion}.
Cha and Orr use the image of the fundamental class in the third
homology of a Vogel--Levine quotient to define invariants of closed
oriented $3$-manifolds.
For three-manifold groups with isomorphic quotients at a given stage,
the reduced Milnor invariants of Cha and Orr agree if and only if the
successor quotients are isomorphic~\cite[Theorem~E]{cha-orr}.
In the $4$-manifolds below the image of the fundamental class vanishes
in $H_4(L_\alpha\pi_1)$ at every stage.

\begin{maintheorem}\label{top:main}
Fix an integer $d\ge1$.
For each positive integer $m\equiv1\pmod8$ there is a closed connected
oriented smooth spin $4$-manifold $X_{d,m}$ with torsion-free polycyclic
fundamental group $G_{d,m}$ such that the following hold.
\begin{enumerate}[label=(\arabic*),ref=(\arabic*)]
\item The integral homology groups of the $X_{d,m}$ are isomorphic
in every degree, and their integral intersection forms on
$H_2/\operatorname{tors}$ are isometric.
\item The groups $\mathbb Z_\infty G_{d,m}$ are isomorphic.
The towers $\{L_\beta G_{d,m}\}_{1\le\beta<\omega+d}$ are isomorphic
compatibly with all quotient maps.
\item For any two parameters $r,s$,
\[
 L_{\omega+d}G_{d,r}\cong L_{\omega+d}G_{d,s}
 \quad\Longleftrightarrow\quad s/r\in(\mathbb Q^\times)^2.
\]
\end{enumerate}
\end{maintheorem}

In particular, take $m=1$ and the primes $m\equiv1\pmod8$.
On this infinite family the quotient at $\omega+d$ determines $m$
and gives pairwise distinct integral homology cobordism classes.
Even the $H\mathbb Z$-lengths agree, by Theorem~\ref{intro:main-invariance}
applied to the common pronilpotent completion.

\subsection{\texorpdfstring{$H\mathbb Z$}{HZ}-length of free objects}

The constructions in this paper suggest that canonically defined
groups may have very large $H\mathbb Z$-length.
For free groups and free metabelian groups of rank at least two, the
lower bound can in fact be raised to $\omega^\omega$.
More generally, every group $G$ admitting an epimorphism onto the
wreath product $\mathbb Z\wr\mathbb Z$ satisfies
\[
 \ell_{H\mathbb Z}(G)\ge\omega^\omega.
\]
The proof of this statement was found with the assistance of AI systems.
It requires substantial technical work.
The authors have not yet fully understood the proof and therefore do
not present the statement as a result of this paper.
A formalization in Lean is available in
the GitHub repository~\cite{ionin-mikhailov2026}.

\subsection{Organization of paper}

Section~\ref{sec:preliminaries} recalls the localization tower and
relative central extensions. Section~\ref{sec:polycyclic} treats
polycyclic groups. Sections~\ref{sec:unbounded-lengths}
and~\ref{sec:two-generated-solvable} establish unboundedness for countable
metabelian groups and two-generated solvable groups, respectively.
Appendix~\ref{sec:topological-applications} contains the topological
applications.

\subsection{Formal verification}\label{sec:formal-verification}

Theorems~\ref{intro:main-invariance}, \ref{intro:main-bound},
and~\ref{intro:main-unbounded} have been formally verified in Lean~4.
Each formally verified statement bears a clickable ``Lean~4'' badge
at its upper right, linking directly to the corresponding proof in the
source code~\cite{ionin-mikhailov2026-main}.
The formalization contains no \texttt{sorry} placeholders or axiom declarations.

\subsection{AI use statement}

AI tools were used in drafting and revising the manuscript.

\section{Preliminaries}\label{sec:preliminaries}

\subsection{Homology exact sequences}

A group extension $1\to N\to E\to K\to1$ gives the
Lyndon--Hochschild--Serre spectral sequence in integral homology
\[
 E^2_{p,q}=H_p(K;H_q(N))\Longrightarrow H_{p+q}(E).
\]
The action of $K$ on $H_q(N)$ is induced by conjugation in $E$.
The spectral sequence is functorial in the extension and yields the
five-term exact sequence
\[
 H_2(E)\longrightarrow H_2(K)\xrightarrow{d^2_{2,0}} N/[N,E]
 \longrightarrow H_1(E)\longrightarrow H_1(K)\longrightarrow 0.
\]
The morphism $d^2_{2,0}$ is called the \emph{transgression}.

Let $R\subseteq\mathbb Q$ be a subring. A central extension
$1\to A\to E\to K\to1$ is \emph{$R$-stem} if the induced map
$H_1(E;R)\to H_1(K;R)$ is an isomorphism. For $R=\mathbb Z$,
this means that $A\subseteq[E,E]$, and the extension is called
\emph{stem}. An $R$-stem extension gives a natural exact sequence
\cite[Proposition~3.2]{im2023}
\begin{equation}\label{prelim:stem-sequence}
 H_1(K;R)\otimes_R(A\otimes_{\mathbb Z}R)
 \longrightarrow H_2(E;R)\longrightarrow H_2(K;R)
 \longrightarrow A\otimes_{\mathbb Z}R\longrightarrow0.
\end{equation}

\subsection{Universal relative central extension}
\leavevmode\par

A \emph{relative central extension} (under $\Gamma$) is a commutative
diagram
\[
\begin{tikzcd}
 & & \Gamma \arrow[d, "\widetilde f"'] \arrow[dr, "f"] & & \\
0 \arrow[r] & A \arrow[r] & E \arrow[r] &
G \arrow[r] & 1
\end{tikzcd}
\]
whose bottom row is a central extension.

For a homomorphism $f\colon\Gamma\to G$, let $C(f)$ be the mapping
cone of the induced map $Bf\colon B\Gamma\to BG$ of classifying spaces.
Write $H_i(f)=H_i(C(f);\mathbb Z)$. We call $f$ \emph{perfect} if
$H_1(f)=0$, or equivalently if $H_1(\Gamma)\to H_1(G)$ is surjective.

For perfect $f$, the universal coefficient theorem gives a natural
isomorphism
\[
 H^2(C(f);A)\cong\operatorname{Hom}(H_2(f),A)
\]
for each abelian group $A$. For $A=H_2(f)$, take the class corresponding
to the identity on $H_2(f)$ and represent it by a map $C(f)\to K(H_2(f),2)$.
Write $\overline{t}_f$ for the composite
$BG\to C(f)\to K(H_2(f),2)$.
The homotopy fiber of $\mathsf{hofib}(\overline{t}_f)\to BG$ has
homotopy type $K(H_2(f),1)$, since homotopy pullback preserves
homotopy fibers.
The chosen map from $C(f)$ supplies a nullhomotopy of
$\overline{t}_f\circ Bf$, and hence a specified lift of $Bf$ to the
homotopy fiber:
\[
\definecolor{fibrationgreen}{RGB}{41,163,41}
\begin{tikzcd}[
	cramped, row sep=scriptsize, column sep=10pt,
	/tikz/execute at end picture={
		\coordinate (cofiber-brace) at ([xshift=3pt]cofiber-target.east);
		\coordinate (nullhomotopy-brace) at ([xshift=14pt]cofiber-brace);
		\draw[decorate, decoration={brace, amplitude=1.5pt}, line width=.22pt]
			([yshift=1pt]cofiber-brace |- cofiber-source.north) --
			([yshift=-1pt]cofiber-brace |- cofiber-cone.south)
			coordinate[midway] (cofiber-midpoint);
		\node[rotate=-90, anchor=south, inner sep=0pt, font=\small, text=fibrationgreen]
			at ([xshift=3.5pt]cofiber-midpoint) {cofiber sequence};
		\draw[decorate, decoration={brace, amplitude=1.5pt}, line width=.22pt]
			([yshift=2pt]nullhomotopy-brace |- cofiber-source.north) --
			([yshift=-1pt]nullhomotopy-brace |- cofiber-target.south)
			coordinate[midway] (nullhomotopy-midpoint);
		\node[rotate=-90, anchor=south, inner sep=0pt, font=\small, text=fibrationgreen]
			at ([xshift=3.5pt]nullhomotopy-midpoint) {nullhomotopic};
	}
]
	&[-5pt] & & & & |[alias=cofiber-source]| B\Gamma \\
	|[anchor=base east]| \text{\small\color{fibrationgreen}principal fibration}
	& K(H_2(f),1) && \mathsf{hofib}(\overline{t}_f) && BG \\
	&&&&& |[alias=cofiber-cone]| C(f) \\
	|[anchor=base east]| \text{\small\color{fibrationgreen}path space fibration}
	& \Omega K(H_2(f),2) && PK(H_2(f),2) && |[alias=cofiber-target]| K(H_2(f),2) \\
	&&& {}
	\arrow[curve={height=12pt}, dashed, from=1-6, to=2-4]
	\arrow["Bf", from=1-6, to=2-6]
	\arrow[from=2-2, to=2-4]
	\arrow["\simeq"', from=2-2, to=4-2]
	\arrow[from=2-4, to=2-6]
	\arrow[from=2-4, to=4-4]
	\arrow["\lrcorner"{anchor=center, pos=0.125}, draw=none, from=2-4, to=4-6]
	\arrow[from=2-6, to=3-6]
	\arrow["{\overline{t}_f}"', curve={height=24pt}, from=2-6, to=4-6]
	\arrow[from=3-6, to=4-6]
	\arrow[from=4-2, to=4-4]
	\arrow[from=4-4, to=4-6]
	\arrow["{\simeq *}"{marking, allow upside down}, draw=none, from=4-4, to=5-4]
\end{tikzcd}
\]
Set $E(f)=\pi_1\bigl(\mathsf{hofib}(\overline{t}_f)\bigr)$.
The principal fibration over $BG$ induces a central extension on
fundamental groups, and the lift of $Bf$ induces $e(f)$. This gives
\[
\begin{tikzcd}
 & & \Gamma \arrow[d, "e(f)"'] \arrow[dr, "f"] & & \\
0 \arrow[r] & H_2(f) \arrow[r] & E(f) \arrow[r] &
G \arrow[r] & 1.
\end{tikzcd}
\]

\begin{center}
\setlength{\fboxsep}{6pt}
\fbox{%
  \parbox{\dimexpr\linewidth-2\fboxsep-2\fboxrule\relax}{%
    \textbf{Universal property.}
    If $f\colon\Gamma\to G$ is perfect, then every central extension
    $E\to G$ with a specified lift $\widetilde f\colon\Gamma\to E$
    admits a unique map $E(f)\to E$ over $G$ whose composite with
    $e(f)$ is $\widetilde f$ \cite[Theorem~2.12]{farjoun-segev}.%
  }%
}
\end{center}

\subsection{The localization tower}

Let $LG$ be the $H\mathbb Z$-localization of $G$ and write
$L_\alpha G=LG/\gamma_\alpha(LG)$, where $\gamma_\alpha(LG)$ is the
$\alpha$th term of the transfinite lower central series of $LG$.
Write $\eta_\alpha\colon G\to L_\alpha G$ for the canonical map.
Each $\eta_\alpha$ is perfect. Bousfield's successor formula
\cite[Section~3.4]{bousfield1977} identifies $L_{\alpha+1}G$ with the
universal relative central extension $E(\eta_\alpha)$:
\[
\begin{tikzcd}
 & & G \arrow[d, "e(\eta_\alpha)=\eta_{\alpha+1}"'] \arrow[dr, "\eta_\alpha"] & & \\
0 \arrow[r] & H_2(\eta_\alpha) \arrow[r] & L_{\alpha+1}G \arrow[r] &
L_\alpha G \arrow[r] & 1.
\end{tikzcd}
\]
For $\alpha\ge2$, the map $\eta_\alpha$ is an isomorphism on $H_1$.
The five-term sequence for the extension
$1\to\gamma_\alpha(LG)\to LG\to L_\alpha G\to1$ identifies
$\gamma_\alpha(LG)/\gamma_{\alpha+1}(LG)$ with
\[
 h_\alpha(G)\vcentcolon=
 \coker\bigl(H_2(G)\longrightarrow H_2(L_\alpha G)\bigr),
\]
since $H_2(G)\to H_2(LG)$ is surjective.
The \emph{$H\mathbb Z$-length} $\ell_{H\mathbb Z}(G)$ is the least
$\alpha$ with $\gamma_\alpha(LG)=1$. Hence, for $\alpha\ge2$,
\[
 \ell_{H\mathbb Z}(G)\le\alpha
 \quad\Longleftrightarrow\quad
 h_\alpha(G)=0.
\]

For finitely generated $G$, we have $L_\omega G=\widehat G$ and
$\eta_\omega$ identifies with the pronilpotent completion map $G\to\widehat G$
\cite[Proposition~3.14]{bousfield1977}.

\section{Polycyclic groups}\label{sec:polycyclic}

\subsection{Obstruction formula}

For a group $Q$, let $I(Q)=\Ker(\mathbb Z[Q]\to\mathbb Z)$ be its
augmentation ideal. For a right $\mathbb Z[Q]$-module $M$, write
$M_Q\vcentcolon=M/MI(Q)$ for the group of coinvariants.

\begin{samepage}
\begin{theorem}\label{pc:formula}
Let $G$ be finitely generated and suppose its completion map fits into
the commutative diagram of extensions
\[
\begin{tikzcd}
1 \arrow[r] & K \arrow[r] \arrow[d] & G \arrow[r] \arrow[d] &
Q \arrow[r] \arrow[d, equal] & 1 \\
1 \arrow[r] & S \arrow[r] & \widehat G \arrow[r] & Q \arrow[r] & 1.
\end{tikzcd}
\]
Assume the following.
\begin{enumerate}[label=(\arabic*),ref=(\arabic*)]
\item\label{pc:h1-comparison}
The map $H_p(Q;H_1(K))\to H_p(Q;H_1(S))$ is an isomorphism for $p=0,1,2$.
\item\label{pc:bounded-exponent}
$H_1(S)_Q$ has bounded exponent.
\item\label{pc:divisibility}
$h_{\omega+n}(G)$ is divisible for every $n\ge0$.
\end{enumerate}
Then
\begin{equation}\label{pc:obstructions}
 h_{\omega+n}(G)\cong
 \frac{\im\bigl(H_2(K)\to H_2(S)\bigr)+H_2(S)\cdot I(Q)^n}
      {\im\bigl(H_2(K)\to H_2(S)\bigr)+H_2(S)\cdot I(Q)^{n+1}},
 \qquad n\ge0.
\end{equation}
\end{theorem}
\end{samepage}

\begin{proof}
For $n\ge0$, set
\[
 S_n=\Ker\bigl(L_{\omega+n}G\longrightarrow\widehat G\longrightarrow Q\bigr).
\]
We prove by induction that the following hold.
\begin{enumerate}[label=(\alph*),ref=(\alph*)]
\item\label{pc:induction-coinvariants}
$\bigl(\Ker(H_2(S_n)\to H_2(S))\bigr)_Q=0$.
\item\label{pc:induction-h1}
The projection induces an isomorphism $H_1(S_n)\cong H_1(S)$.
\item\label{pc:induction-image}
$\im\bigl(H_2(S_n)\to H_2(S)\bigr)
=\im\bigl(H_2(K)\to H_2(S)\bigr)+H_2(S)\cdot I(Q)^n$.
\end{enumerate}
The assertions hold for $n=0$, since $S_0=S$.
Assume \ref{pc:induction-coinvariants}--\ref{pc:induction-image}
hold for $n$.

We first claim that
\begin{equation}\label{pc:cokernel-comparison}
 h_{\omega+n}(G)
 =\coker\bigl(H_2(K)_Q\to H_2(S_n)_Q\bigr).
\end{equation}
Compare the homological Lyndon--Hochschild--Serre spectral sequences
of the extensions with kernels $K$ and $S_n$ over $Q$:
\[
\begin{tikzcd}[
 cramped, column sep=20pt, row sep=scriptsize,
 /tikz/execute at end picture={
   \node[draw, fit=(source-page)(source-abutment), inner xsep=5pt,
     inner ysep=3pt] (source-sequence) {};
   \node[draw, fit=(target-page)(target-abutment), inner xsep=5pt,
     inner ysep=3pt] (target-sequence) {};
   \draw[-{tikzcd to}, shorten <=2pt, shorten >=2pt]
     (source-sequence.east) -- (target-sequence.west |- source-sequence.east);
   \node[anchor=base west, inner sep=0pt]
     at ([xshift=2pt]target-sequence.south east) {.};
 }
]
 |[alias=source-page]| {}^{\mathrm{I}}E^2_{p,q}=H_p(Q;H_q(K)) &&
 |[alias=target-page]| {}^{\mathrm{II}}E^2_{p,q}=H_p(Q;H_q(S_n)) \\
 |[alias=source-abutment]| H_{p+q}(G) &&
 |[alias=target-abutment]| H_{p+q}(L_{\omega+n}G)
 \arrow["\Rightarrow"{marking, allow upside down}, draw=none, from=1-1, to=2-1]
 \arrow["\Rightarrow"{marking, allow upside down}, draw=none, from=1-3, to=2-3]
\end{tikzcd}
\]
On the $E^2$-page the comparison is the identity in row zero and an
isomorphism at $(p,1)$ for $p\le2$, by hypothesis~\ref{pc:h1-comparison}
and the isomorphism $H_1(S_n)\cong H_1(S)$ in~\ref{pc:induction-h1}.
It is therefore an isomorphism at $(2,0)$ and $(1,1)$ on $E^\infty$:
these terms are respectively the kernel of $d^2_{2,0}$ and the
cokernel of $d^2_{3,0}$. Therefore,
\[
 \coker\bigl({}^{\mathrm{I}}E^\infty_{0,2}
   \to {}^{\mathrm{II}}E^\infty_{0,2}\bigr)
 =\coker\bigl(H_2(G)\to H_2(L_{\omega+n}(G))\bigr)
 =h_{\omega+n}(G).
\]

The only differentials entering $(0,2)$ have sources $E^2_{2,1}$ and
$E^3_{3,0}$. The comparison is an isomorphism on both sources, since
$E^3_{3,0}=\Ker d^2_{3,0}$. Thus passing from $E^2_{0,2}$ to
$E^\infty_{0,2}$ preserves the cokernel of the comparison.
The claim is proved.

By induction hypothesis~\ref{pc:induction-coinvariants} for $n$,
\[
 \Ker\bigl(H_2(S_n)\to H_2(S)\bigr)
 =\Ker\bigl(H_2(S_n)\to H_2(S)\bigr)\cdot I(Q)
 \subseteq H_2(S_n)\cdot I(Q).
\]
Therefore,
\begingroup
\thickmuskip=2.5mu
\medmuskip=3mu
\begin{align*}
 \coker\bigl(H_2(K)_Q\to H_2(S_n)_Q\bigr)
 &=\cfrac{H_2(S_n)}
      {H_2(S_n)\cdot I(Q)+\im\bigl(H_2(K)\to H_2(S_n)\bigr)}\\
 &=\frac{\im\bigl(H_2(S_n)\to H_2(S)\bigr)}
      {\im\bigl(H_2(K)\to H_2(S)\bigr)
       +\im\bigl(H_2(S_n)\to H_2(S)\bigr)\cdot I(Q)}.
\end{align*}
\endgroup
The image of $H_2(K)\to H_2(S)$ is $Q$-stable, so
\ref{pc:induction-image} gives \eqref{pc:obstructions}.

The maps to $Q$ commute with the tower projection, so $S_{n+1}$
is the inverse image of $S_n$ in $L_{\omega+n+1}G$. Restricting the
tower extension gives
\begin{equation}\label{pc:restricted-extension}
 1\longrightarrow h_{\omega+n}(G)\longrightarrow S_{n+1}
 \longrightarrow S_n\longrightarrow1.
\end{equation}
This is the pullback of the tower extension along
$S_n\hookrightarrow L_{\omega+n}G$.
By naturality of the transgression applied to the morphism from this
restricted central extension to the tower extension, its transgression is
the composite
$H_2(S_n)\to H_2(L_{\omega+n}G)\to h_{\omega+n}(G)$,
which is surjective by~\eqref{pc:cokernel-comparison}.
The five-term exact sequence therefore makes
$H_1(S_{n+1})\to H_1(S_n)$ an isomorphism, proving
\ref{pc:induction-h1} for $n+1$.

Thus~\eqref{pc:restricted-extension} is a stem extension.
Apply~\eqref{prelim:stem-sequence} with $R=\mathbb Z$.
In particular,
\begin{equation}\label{pc:stem-image}
\begin{aligned}
 \im\bigl(H_2(S_{n+1})\to H_2(S_n)\bigr)
 &=\Ker\bigl(H_2(S_n)\to h_{\omega+n}(G)\bigr)\\
 &\overset{\mathclap{\text{\raisebox{2ex}{by \eqref{pc:cokernel-comparison}}}}}{=}
 \im\bigl(H_2(K)\to H_2(S_n)\bigr)+H_2(S_n)\cdot I(Q).
\end{aligned}
\end{equation}
Applying the projection $H_2(S_n)\to H_2(S)$ to \eqref{pc:stem-image}
and using \ref{pc:induction-image} for $n$ yields
\begin{align*}
 \im\bigl(H_2(S_{n+1})\to H_2(S)\bigr)
 &=\im\bigl(H_2(K)\to H_2(S)\bigr)
 +\im\bigl(H_2(S_n)\to H_2(S)\bigr)\cdot I(Q)\\
 &\overset{\mathclap{\text{\raisebox{2ex}{by \ref{pc:induction-image}}}}}{=}
 \im\bigl(H_2(K)\to H_2(S)\bigr)+H_2(S)\cdot I(Q)^{n+1},
\end{align*}
which gives \ref{pc:induction-image} for $n+1$.

By \ref{pc:induction-coinvariants} for $n$, the kernel of
$H_2(S_n)\to H_2(S)$ lies in $H_2(S_n)\cdot I(Q)$ and hence
in the image in \eqref{pc:stem-image}.
Using $H_1(S_n)\cong H_1(S)$, restriction
of~\eqref{prelim:stem-sequence} gives an exact sequence of $Q$-modules:
\[
 H_1(S)\otimes h_{\omega+n}(G)\longrightarrow
 \Ker\bigl(H_2(S_{n+1})\to H_2(S)\bigr)
 \longrightarrow\Ker\bigl(H_2(S_n)\to H_2(S)\bigr)\longrightarrow0 .
\]
Conjugation acts trivially on $h_{\omega+n}(G)$, since it is central
in $L_{\omega+n+1}G$. The coinvariants of the first term are therefore
$H_1(S)_Q\otimes h_{\omega+n}(G)$. This tensor product vanishes by
hypotheses~\ref{pc:bounded-exponent} and~\ref{pc:divisibility}.
Right exactness of coinvariants gives
$\bigl(\Ker(H_2(S_{n+1})\to H_2(S))\bigr)_Q=0$, proving
\ref{pc:induction-coinvariants} and completing the induction.
\end{proof}

\begin{corollary}\label{pc:stopping-cor}
Under the hypotheses of \autoref{pc:formula}, the following hold.
\begin{enumerate}[label=(\arabic*),ref=(\arabic*)]
\item\label{pc:stopping-exponent}
If $c\cdot H_2(S)\cdot I(Q)^n\subseteq H_2(S)\cdot I(Q)^{n+1}$
for some $c>0$, then $\ell_{H\mathbb Z}(G)\le\omega+n$.
\item\label{pc:stopping-finite-generation}
If $\im\bigl(H_2(K)\to H_2(S)\bigr)$ is finitely generated, then
\begin{equation*}
 h_{\omega+n}(G)=0
 \quad\Longleftrightarrow\quad
 \frac{H_2(S)\cdot I(Q)^n}{H_2(S)\cdot I(Q)^{n+1}}
 \text{ is finitely generated}.
\end{equation*}
\end{enumerate}
\end{corollary}

\begin{proof}
Put $M=H_2(S)$, $A=\im\bigl(H_2(K)\to M\bigr)$, and $I=I(Q)$.
By \eqref{pc:obstructions}, there is an exact sequence
\[
 A\cap MI^n\longrightarrow\frac{MI^n}{MI^{n+1}}
 \longrightarrow h_{\omega+n}(G)\longrightarrow0.
\]
Under condition~\ref{pc:stopping-exponent}, multiplication by $c$
annihilates $h_{\omega+n}(G)$ by~\eqref{pc:obstructions}.
Since this group is divisible, it is zero, so the tower stops by
stage $\omega+n$.

Under the hypothesis of~\ref{pc:stopping-finite-generation}, the
intersection $A\cap MI^n$ is finitely generated. Thus vanishing of
$h_{\omega+n}(G)$ implies finite generation of $MI^n/MI^{n+1}$.
Conversely, if this quotient is finitely generated, its divisible
quotient $h_{\omega+n}(G)$ is zero.
\end{proof}

\subsection{Completed kernel}

\begin{lemma}\label{pc:divisibility-criterion}
Let $G$ be finitely generated. If the completion map induces a surjection
\[
 H_2(G;\mathbb Z/p)\longrightarrow H_2(\widehat G;\mathbb Z/p)
\]
for every prime~$p$, then $h_{\omega+n}(G)$ is divisible for every $n\ge0$.
\end{lemma}

\begin{proof}
Since completion induces an isomorphism on $H_1$, we have
\[
 H_2(C(\eta_\omega))=h_\omega(G),\qquad H_1(C(\eta_\omega))=0.
\]
Universal coefficients therefore identify
$H_2(C(\eta_\omega);\mathbb F_p)$ with $h_\omega(G)/ph_\omega(G)$.
The former vanishes by the surjectivity hypothesis and the homology
exact sequence of the cone. Thus $h_\omega(G)/ph_\omega(G)=0$ for every
prime~$p$, so $h_\omega(G)$ is divisible.

For $\alpha\ge2$, commutation in $LG$ induces a surjection
\[
 h_\alpha(G)\otimes H_1(G)\twoheadrightarrow h_{\alpha+1}(G).
\]
Here we use $H_1(LG)=H_1(G)$ and the bilinearity of commutators
modulo $\gamma_{\alpha+2}(LG)$.
Surjectivity follows from
$\gamma_{\alpha+1}(LG)=[\gamma_\alpha(LG),LG]$.
The source is divisible whenever $h_\alpha(G)$ is divisible.
Induction now proves the claim.
\end{proof}

\begin{corollary}\label{pc:polycyclic-divisibility}
If $G$ is polycyclic, then $h_{\omega+n}(G)$ is divisible for every $n\ge0$.
\end{corollary}

\begin{proof}
By~\cite[Theorem~4.9]{ivanov2018}, the map
$H_2(G;\mathbb Z/p)\to H_2(\widehat G;\mathbb Z/p)$ is surjective for
every prime~$p$. The result follows from Lemma~\ref{pc:divisibility-criterion}.
\end{proof}

For a group $G$ and $n\ge1$, let $\gamma_n^{\mathbb Q}(G)$ be the
inverse image of the torsion subgroup of $G/\gamma_n(G)$. Suppose $G$
is polycyclic. The series $\gamma_*^{\mathbb Q}(G)$ stabilizes
by~\cite[Proposition~4.7]{ivanov2018}. Choose $m\ge2$ such that
$\gamma_m^{\mathbb Q}(G)=\gamma_{m+1}^{\mathbb Q}(G)$.

Set
\[
 \overline{\gamma_m^{\mathbb Q}(G)}
 =\varprojlim_{n\ge m}\gamma_m^{\mathbb Q}(G)/\gamma_n(G).
\]
For $n\ge m$, the quotient map $G\to G/\gamma_m^{\mathbb Q}(G)$ factors
through $G/\gamma_n(G)$. Passing to the inverse limit gives the morphism
of extensions
\begin{equation}\label{pc:completed-kernel-extensions}
\begin{tikzcd}[column sep=small]
1 \arrow[r] & \gamma_m^{\mathbb Q}(G) \arrow[r] \arrow[d] &
G \arrow[r] \arrow[d] & G/\gamma_m^{\mathbb Q}(G) \arrow[r] \arrow[d, equal] & 1 \\
1 \arrow[r] & \overline{\gamma_m^{\mathbb Q}(G)} \arrow[r] &
\widehat G \arrow[r] & G/\gamma_m^{\mathbb Q}(G) \arrow[r] & 1.
\end{tikzcd}
\end{equation}
\begin{lemma}\label{pc:applicability}
If $G$ is polycyclic, the morphism of extensions
\eqref{pc:completed-kernel-extensions} satisfies conditions
\ref{pc:h1-comparison}--\ref{pc:divisibility} of Theorem~\ref{pc:formula}.
\end{lemma}

\begin{proof}
\emph{Condition~\ref{pc:h1-comparison}.}
For $n\ge m$, the quotients $\gamma_m^{\mathbb Q}(G)/\gamma_n(G)$ are
the finite torsion subgroups of $G/\gamma_n(G)$. The image of
$\gamma_m^{\mathbb Q}(G)$ is dense in their inverse limit because it
surjects onto each quotient. Since $\gamma_m^{\mathbb Q}(G)$ is finitely
generated, the inverse limit is a topologically finitely generated
profinite group. Its commutator subgroup is closed by Nikolov and
Segal~\cite[Theorem~1.4]{nikolov_segal} and maps onto the commutator
subgroup of each finite quotient. Thus abelianization gives
\[
 H_1\bigl(\overline{\gamma_m^{\mathbb Q}(G)}\bigr)
 \cong\varprojlim_{n\ge m}
 \frac{H_1(\gamma_m^{\mathbb Q}(G))}
      {\im\bigl(\gamma_n(G)\to H_1(\gamma_m^{\mathbb Q}(G))\bigr)}.
\]

On $H_1(\gamma_m^{\mathbb Q}(G))$, a commutator with an element of $G$
acts by conjugation minus the identity. Taking commutators with $G$
therefore multiplies the image of a normal subgroup contained in
$\gamma_m^{\mathbb Q}(G)$ by $I(G/\gamma_m^{\mathbb Q}(G))$. Taking
commutators $n$ times from $\gamma_m(G)\subseteq\gamma_m^{\mathbb Q}(G)$
and $m+n-1$ times from $\gamma_m^{\mathbb Q}(G)\subseteq G$ gives
\[
\begin{multlined}
 H_1(\gamma_m^{\mathbb Q}(G))\cdot I(G/\gamma_m^{\mathbb Q}(G))^{m+n-1}
 \subseteq \im\bigl(\gamma_{m+n}(G)\to H_1(\gamma_m^{\mathbb Q}(G))\bigr)\\
 \subseteq H_1(\gamma_m^{\mathbb Q}(G))\cdot I(G/\gamma_m^{\mathbb Q}(G))^n,
 \qquad n\ge0.
\end{multlined}
\]
The filtrations are cofinal. Hence the map on $H_1$ induced by the left
vertical arrow of~\eqref{pc:completed-kernel-extensions} is completion
with respect to $I(G/\gamma_m^{\mathbb Q}(G))$. The quotient
$G/\gamma_m^{\mathbb Q}(G)$ is finitely generated nilpotent, and
$H_1(\gamma_m^{\mathbb Q}(G))$ is finitely generated as an abelian group.
Brown and Dror's completion theorem~\cite[Section~2.2, Theorem~3]{brown_dror}
therefore gives the homology isomorphisms in all degrees.

\emph{Condition~\ref{pc:bounded-exponent}.}
In degree zero the comparison just proved identifies the coinvariants
of the first homology of the lower kernel in~\eqref{pc:completed-kernel-extensions}
with $\gamma_m^{\mathbb Q}(G)/[\gamma_m^{\mathbb Q}(G),G]$.
Since $\gamma_m(G)\subseteq\gamma_m^{\mathbb Q}(G)$, the denominator
contains $\gamma_{m+1}(G)$. Thus this is a quotient of the finite group
$\gamma_m^{\mathbb Q}(G)/\gamma_{m+1}(G)$ and has bounded exponent.

\emph{Condition~\ref{pc:divisibility}.}
Corollary~\ref{pc:polycyclic-divisibility} gives the
divisibility of $h_{\omega+n}(G)$ for every $n\ge0$.
\end{proof}

\subsection{Finite operator algebras and rational homology}

A rational $\Gamma$-module $V$ is \emph{$\Gamma$-finite} if
\[
 \dim_{\mathbb Q}\im\bigl(\mathbb Q[\Gamma]
 \longrightarrow\operatorname{End}_{\mathbb Q}(V)\bigr)<\infty.
\]
The vector space $V$ itself may be infinite dimensional.

\begin{lemma}\label{pc:finite-extensions}
Let $\Gamma$ be a finitely generated group, and let
\[
 0\longrightarrow U\longrightarrow V\longrightarrow W\longrightarrow0
\]
be an exact sequence of $\mathbb Q[\Gamma]$-modules.
Then $V$ is $\Gamma$-finite if and only if $U$ and $W$ are $\Gamma$-finite.
\end{lemma}

\begin{proof}
Clearly, a subquotient of a $\Gamma$-finite module is $\Gamma$-finite,
which gives the forward implication.
Conversely, split $V\cong U\oplus W$ over $\mathbb Q$.
The action has the form
\[
 \gamma_V=
 \begin{pmatrix}
  \gamma_U & b_\gamma\\
  0 & \gamma_W
 \end{pmatrix},
 \qquad b_\gamma\in\operatorname{Hom}_{\mathbb Q}(W,U),
\]
where $\gamma_U$ and $\gamma_W$ are the induced actions.
Matrix multiplication gives
$b_{\gamma\delta}=\gamma_Ub_\delta+b_\gamma\delta_W$.
Fix a finite symmetric generating set $\Sigma$ of $\Gamma$.
Each $b_\gamma$ is a sum of products $a\,b_s\,c$, with
\[
 s\in\Sigma,\quad
 a\in\im\bigl(\mathbb Q[\Gamma]\to\operatorname{End}_{\mathbb Q}(U)\bigr),\quad
 c\in\im\bigl(\mathbb Q[\Gamma]\to\operatorname{End}_{\mathbb Q}(W)\bigr).
\]
These products span a finite-dimensional space, as do the diagonal blocks.
Hence $V$ is $\Gamma$-finite.
\end{proof}

\begin{lemma}\label{pc:abelian-rational-homology}
Let a finitely generated group $\Gamma$ act on an abelian group $D$.
Suppose $D\otimes\mathbb Q$ is $\Gamma$-finite.
Let $k$ be a field of characteristic zero and $W$ a
$k[D\rtimes\Gamma]$-module finite dimensional over $k$.
If $W$ is $\Gamma$-finite as a rational module, then so is
$H_j(D;W)$ for every $j\ge0$.
\end{lemma}

\begin{proof}
Finite dimension gives an integer $n\ge0$ with
\[
 I(D)^nW=I(D)^{n+1}W.
\]
Apply Nakayama's lemma to $I(D)^nW$ over $k[D]$
\cite[Corollary~2.5]{atiyah-macdonald}.
It gives
\[
 u\in\Ker(k[D]\to k),\qquad (1-u)I(D)^nW=0.
\]
Since $D$ is abelian, every element of $D$ acts trivially on homology
through the coefficient action. Thus the augmentation-zero element $u$
induces zero on homology. As $u$ acts as the identity on $I(D)^nW$, we obtain
\[
 H_j(D;I(D)^nW)=0,\qquad
 H_j(D;W)\cong H_j(D;W/I(D)^nW).
\]

The quotient has a finite filtration by augmentation powers.
These are $\Gamma$-invariant, and $D$ acts trivially on each factor.
The coefficient exact sequences and Lemma~\ref{pc:finite-extensions}
therefore reduce the proof to trivial $D$-action. In that case,
\[
 H_j(D;W)\cong
 \Lambda^j_{\mathbb Q}(D\otimes\mathbb Q)\otimes_{\mathbb Q}W,
\]
by~\cite[V.6.4(ii)]{brown}.
Both factors are $\Gamma$-finite, so the result follows.
\end{proof}

\begin{lemma}\label{pc:solvable-h1}
Let a finitely generated group $\Gamma$ act on a group $D$ with a finite
$\Gamma$-invariant normal series having abelian factors with
$\Gamma$-finite rationalizations.
If $k$ is a field of characteristic zero and $W$ is a $\Gamma$-finite
$k[D\rtimes\Gamma]$-module finite dimensional over $k$, then
$H_1(D;W)$ is $\Gamma$-finite.
\end{lemma}

\begin{proof}
Choose such a series $D=D_0\supseteq\cdots\supseteq D_d=1$ and induct on $d$.
The case $D=1$ is immediate.
For the extension $D_{d-1}\to D\to D/D_{d-1}$, the five-term
sequence gives
\[
 H_1(D_{d-1};W)_{D/D_{d-1}}
 \longrightarrow H_1(D;W)
 \longrightarrow H_1(D/D_{d-1};W_{D_{d-1}})\longrightarrow0.
\]
The first term is $\Gamma$-finite by
Lemma~\ref{pc:abelian-rational-homology}.
The last is $\Gamma$-finite by induction, since $W_{D_{d-1}}$ remains
finite dimensional over $k$ and $\Gamma$-finite.
Apply Lemma~\ref{pc:finite-extensions} to the short exact sequence
defined by the image of the first map.
\end{proof}

Let $\pi$ be a finite set of prime integers.
A profinite group is \emph{pro-$\pi$} if the orders of its finite
continuous quotients involve only primes in $\pi$.

\begin{lemma}\label{pc:solvable-rational-homology}
Let $\pi$ be a finite set of primes.
Suppose a finitely generated group $\Gamma$ acts continuously on a
pro-$\pi$ group $D$ with a finite $\Gamma$-invariant closed normal series
\[
 D=D_0\supseteq\cdots\supseteq D_d=1.
\]
Assume the factors $D_i/D_{i+1}$ are abelian and topologically finitely generated.
If their rationalizations are $\Gamma$-finite, then
$H_2(D;\mathbb Q)$ is $\Gamma$-finite.
\end{lemma}

\begin{proof}
We induct on $d$, the case $D=1$ being immediate.
For the extension $D_{d-1}\to D\to D/D_{d-1}$, the
Lyndon--Hochschild--Serre spectral sequence with trivial rational
coefficients has three second-page terms in total degree two:
\[
\begin{aligned}
 E^2_{2,0}&=H_2(D/D_{d-1};\mathbb Q),\\
 E^2_{1,1}&=H_1(D/D_{d-1};D_{d-1}\otimes\mathbb Q),\\
 E^2_{0,2}&=\bigl(\Lambda^2_{\mathbb Q}
                   (D_{d-1}\otimes\mathbb Q)\bigr)_{D/D_{d-1}}.
\end{aligned}
\]
The first is $\Gamma$-finite by induction, and the last by
closure under tensor products and subquotients.

For $E^2_{1,1}$, the topologically finitely generated abelian pro-$\pi$
group $D_{d-1}$ has rationalization
\[
 D_{d-1}\otimes\mathbb Q\cong
 \bigoplus_{p\in\pi}\mathbb Q_p^{r_p}.
\]
These summands are invariant under conjugation and under $\Gamma$,
and both actions are $\mathbb Q_p$-linear by continuity.
Each summand is $\Gamma$-finite as a rational submodule.
Apply Lemma~\ref{pc:solvable-h1} to $D/D_{d-1}$ with $k=\mathbb Q_p$
and $W$ each summand in turn.
Homology commutes with finite direct sums, so $E^2_{1,1}$ is $\Gamma$-finite.
The finite filtration on $H_2(D;\mathbb Q)$ and
Lemma~\ref{pc:finite-extensions} prove the claim.
\end{proof}

\subsection{An upper bound for the \texorpdfstring{$H\mathbb Z$}{HZ}-length}

An abelian group is \emph{Artinian} if every descending chain of
subgroups stabilizes.

\begin{lemma}\label{pc:bounded-augmentation-layers}
Let $Q$ be finitely generated and $M$ a right $\mathbb Z[Q]$-module.
Suppose $M\otimes\mathbb Q$ is $Q$-finite and the torsion subgroup
of $M$ is Artinian.
Then $M\cdot I(Q)^n/M\cdot I(Q)^{n+1}$ has bounded exponent for
all sufficiently large $n$.
\end{lemma}

\begin{proof}
Let $A$ be the image of $\mathbb Q[Q]$ in
$\operatorname{End}_{\mathbb Q}(M\otimes\mathbb Q)$, and let $J\subseteq A$
be the image of the rational augmentation ideal.
Since $A$ is finite dimensional, the descending chain $J^n$ stabilizes.
Choose $n\ge1$ such that $J^n=J^{n+1}$.
The epimorphism
\[
 H_1(Q)^{\otimes n}\twoheadrightarrow I(Q)^n/I(Q)^{n+1}
\]
shows that the target is finitely generated.
Lift a finite set of generators to $I(Q)^n$.
On the rationalization, each lift acts as a rational linear combination of operators from
$I(Q)^{n+1}$.
Clearing the finitely many denominators gives a positive integer $c$ with
\[
 cM\cdot I(Q)^n\subseteq M\cdot I(Q)^{n+1}
 +\operatorname{tors}M.
\]
The augmentation powers of $\operatorname{tors}M$ stabilize by the
Artinian hypothesis. Thus
\[
 (\operatorname{tors}M)\cdot I(Q)^k
 =(\operatorname{tors}M)\cdot I(Q)^{n+k+1}
 \subseteq M\cdot I(Q)^{n+k+1},\quad k\gg0.
\]
Multiplying the inclusion for $cM\cdot I(Q)^n$ by $I(Q)^k$ now gives
\[
 cM\cdot I(Q)^{n+k}\subseteq M\cdot I(Q)^{n+k+1}.\qedhere
\]
\end{proof}

\begin{theorem}\label{pc:bound}
Every polycyclic group $G$ satisfies
$\ell_{H\mathbb Z}(G)<\omega+\omega$.
\end{theorem}

\begin{proof}
Consider the completed kernel in~\eqref{pc:completed-kernel-extensions}.
By Lemma~\ref{pc:applicability} and
Corollary~\ref{pc:stopping-cor}\ref{pc:stopping-exponent}, it suffices
to apply Lemma~\ref{pc:bounded-augmentation-layers} to its second homology.
We check the torsion and rational hypotheses in turn.

Let $\pi$ be the prime divisors of
$|\gamma_m^{\mathbb Q}(G)/\gamma_{m+1}(G)|$.
The commutator epimorphisms
\[
 \bigl(\gamma_m(G)/\gamma_{m+1}(G)\bigr)
 \otimes H_1(G)^{\otimes(n-m)}
 \twoheadrightarrow\gamma_n(G)/\gamma_{n+1}(G),
 \qquad n\ge m,
\]
show that every $\gamma_m^{\mathbb Q}(G)/\gamma_n(G)$ is a finite
$\pi$-group.
Thus the completed kernel is pro-$\pi$.
Applying~\cite[Theorem~3.11]{ivanov2018} to these quotients of the
polycyclic group $\gamma_m^{\mathbb Q}(G)$ gives
\[
 H_3\bigl(\overline{\gamma_m^{\mathbb Q}(G)};\mathbb F_p\bigr)
 \cong\varprojlim_{n\ge m}
 H_3\bigl(\gamma_m^{\mathbb Q}(G)/\gamma_n(G);\mathbb F_p\bigr).
\]
The source is finite by the same theorem.
For $p\notin\pi$, it is zero by averaging in the finite quotients.
Universal coefficients give
\[
 H_3\bigl(\overline{\gamma_m^{\mathbb Q}(G)};\mathbb F_p\bigr)
 \twoheadrightarrow\operatorname{Tor}_1^{\mathbb Z}
 \bigl(H_2(\overline{\gamma_m^{\mathbb Q}(G)}),\mathbb F_p\bigr).
\]
Hence the subgroup of the second homology killed by $p$ is finite,
and is zero for $p\notin\pi$.

Let $T$ be the torsion subgroup of
$H_2(\overline{\gamma_m^{\mathbb Q}(G)})$, and write $T_p$ for its
$p$-primary component. The subgroup $T_p[p]=\{x\in T_p\mid px=0\}$
is finite, and its inclusion into its injective hull extends to an
embedding of $T_p$. Thus $T_p$ is Artinian. Since only primes in $\pi$
occur, $T$ is Artinian.

For rational homology, take the closures of the images of the derived
series of $\gamma_m^{\mathbb Q}(G)$ in
$\overline{\gamma_m^{\mathbb Q}(G)}$.
Continuity of conjugation and commutators gives a finite $G$-invariant
closed normal series with abelian factors.
Each factor has a dense image of the corresponding discrete derived factor.
The latter is finitely generated abelian, so the completed factor is
topologically finitely generated.

Conjugation on each discrete factor has a finite-dimensional rational
operator algebra. Every relation in this algebra also holds on the
completed factor:
\[
 \operatorname{Ann}_{\mathbb Q[G]}
 \left(\left(\gamma_m^{\mathbb Q}(G)^{(i)}/
 \gamma_m^{\mathbb Q}(G)^{(i+1)}\right)\otimes\mathbb Q\right)
 \subseteq\operatorname{Ann}_{\mathbb Q[G]}
 \left(\left(\overline{\gamma_m^{\mathbb Q}(G)^{(i)}}/
 \overline{\gamma_m^{\mathbb Q}(G)^{(i+1)}}\right)\otimes\mathbb Q\right).
\]
Indeed, clear denominators and multiply by the
exponent of the discrete factor's torsion subgroup.
The resulting integral operator vanishes on a dense subgroup,
and hence everywhere by continuity.
The completed factor's operator algebra is therefore a quotient
of the discrete one.
Thus every completed factor has $G$-finite rationalization.
Lemma~\ref{pc:solvable-rational-homology} shows that
$H_2\bigl(\overline{\gamma_m^{\mathbb Q}(G)};\mathbb Q\bigr)$ is $G$-finite.
The action factors through $G/\gamma_m^{\mathbb Q}(G)$:
the kernel acts by inner automorphisms.
Lemma~\ref{pc:bounded-augmentation-layers} now applies.
\end{proof}

\subsection{Example}

For $k\ge1$, let $\nu$ be the nilpotent Jordan block on $\mathbb Z^k$ given by
\[
 \nu e_1=0,\qquad \nu e_i=e_{i-1},\qquad 2\le i\le k.
\]
Let $\langle t\rangle$ be infinite cyclic and define a polycyclic group
\[
 G_k=\mathbb Z^k\rtimes_{-(1+\nu)}\langle t\rangle,
 \qquad tvt^{-1}=-(1+\nu)v.
\]
\begin{proposition}\label{pc:jordan-length}
For every $k\ge1$,
\[
 \ell_{H\mathbb Z}(G_k)=\omega+2k-1.
\]
\end{proposition}

\begin{proof}
Commutation with $t$ gives
\[
 \gamma_{n+1}(G_k)=(2+\nu)^n\mathbb Z^k,\qquad n\ge1.
\]
These subgroups have finite index in $\mathbb Z^k$, so
$\gamma_n^{\mathbb Q}(G_k)=\mathbb Z^k$ for $n\ge2$.
Direct computations give
\[
 2^k\mathbb Z^k\subseteq(2+\nu)\mathbb Z^k,
 \qquad (2+\nu)^k\mathbb Z^k\subseteq2\mathbb Z^k.
\]
Iterating these inclusions shows that the lower central filtration
on $\mathbb Z^k$ is cofinal with the $2$-adic filtration. Hence
\[
 \widehat{G_k}=\mathbb Z_2^k\rtimes_{-(1+\nu)}\langle t\rangle.
\]

Apply Lemma~\ref{pc:applicability} and
Corollary~\ref{pc:stopping-cor}\ref{pc:stopping-finite-generation}
to the kernel comparison $\mathbb Z^k\to\mathbb Z_2^k$ over $\langle t\rangle$.
The image of $H_2(\mathbb Z^k)$ is finitely generated, since
$H_2(\mathbb Z^k)=\Lambda^2_{\mathbb Z}\mathbb Z^k$.
As $H_2(\mathbb Z_2^k)=\Lambda^2_{\mathbb Z}(\mathbb Z_2^k)$, we obtain
\begin{equation}\label{pc:jordan-vanishing}
 h_{\omega+n}(G_k)=0
 \quad\Longleftrightarrow\quad
 \frac{\Lambda^2_{\mathbb Z}(\mathbb Z_2^k)\cdot I(\langle t\rangle)^n}
      {\Lambda^2_{\mathbb Z}(\mathbb Z_2^k)\cdot I(\langle t\rangle)^{n+1}}
 \text{ is finitely generated},\qquad n\ge0.
\end{equation}
Conjugation by $t$ acts on the exterior square as
$\Lambda^2_{\mathbb Z}(1+\nu)$.
On the tensor square, the operator before passing to the exterior square is
\[
 (1+\nu)\otimes(1+\nu)-1
 =\nu\otimes1+1\otimes\nu+\nu\otimes\nu.
\]
A nonzero monomial has degree at most $k-1$ in each tensor factor.
Thus the $(2k-1)$st power vanishes.
In the $(2k-2)$nd power, the only surviving monomial is
$\nu^{k-1}\otimes\nu^{k-1}$, with coefficient $\binom{2k-2}{k-1}$.
Passing to the exterior square gives
\[
\begin{aligned}
 \Lambda^2_{\mathbb Z}(\mathbb Z_2^k)\cdot I(\langle t\rangle)^{2k-1}&=0,\\
 \Lambda^2_{\mathbb Z}(\mathbb Z_2^k)\cdot I(\langle t\rangle)^{2k-2}
 &=\binom{2k-2}{k-1}\Lambda^2_{\mathbb Z}(\mathbb Z_2e_1).
\end{aligned}
\]
The second group has infinite rank, since
\[
 \Lambda^2_{\mathbb Z}(\mathbb Z_2e_1)\otimes\mathbb Q
 \cong\Lambda^2_{\mathbb Q}\mathbb Q_2
\]
and $\mathbb Q_2$ is infinite dimensional over $\mathbb Q$.
It is therefore not finitely generated.
By~\eqref{pc:jordan-vanishing},
\[
 h_{\omega+2k-2}(G_k)\ne0,\qquad h_{\omega+2k-1}(G_k)=0.\qedhere
\]
\end{proof}

\subsection{Invariance under pronilpotent completion}

\begin{theorem}\label{pc:invariance}
If polycyclic groups $G$ and $H$ have isomorphic pronilpotent
completions as abstract groups, then
$\ell_{H\mathbb Z}(G)=\ell_{H\mathbb Z}(H)$.
\end{theorem}

\begin{proof}
Stallings' theorem~\cite[Theorem~3.4]{stallings} applied to $G\to LG$
gives $G/\gamma_n(G)\cong L_nG$ for $n\ge1$.
Since $\gamma_\omega(LG)\subseteq\gamma_n(LG)$, passage to
$L_\omega G=\widehat G$ also gives
$L_nG\cong\widehat G/\gamma_n(\widehat G)$.
Use these isomorphisms at $n$ and $n+1$.
If two successive terms of the lower central series of $LG$ agree,
all subsequent terms agree with them.
Transfinite nilpotence then forces this common subgroup to be trivial.
Hence
\[
 \ell_{H\mathbb Z}(G)\le n
 \quad\Longleftrightarrow\quad
 \gamma_n(\widehat G)/\gamma_{n+1}(\widehat G)=1.
\]
Thus the completion determines every finite length bound.

Choose a common stabilization index $m\ge2$ in
\eqref{pc:completed-kernel-extensions}.
The completed kernel $\overline{\gamma_m^{\mathbb Q}(G)}$ is the
inverse image of the torsion subgroup of the abstract nilpotent quotient
$\widehat G/\gamma_m(\widehat G)$.
In particular, $\overline{\gamma_m^{\mathbb Q}(G)}
=\gamma_m^{\mathbb Q}(\widehat G)$ is characteristic.
An abstract isomorphism of completions identifies these kernels,
their quotients and the conjugation actions on homology.

The group $\gamma_m^{\mathbb Q}(G)$ is polycyclic.
Its second integral homology is therefore finitely generated
\cite[Section~2.6(4)]{bieri}.
Lemma~\ref{pc:applicability} and
Corollary~\ref{pc:stopping-cor}\ref{pc:stopping-finite-generation} give
\[
 h_{\omega+n}(G)=0
 \quad\Longleftrightarrow\quad
 \frac{H_2(\gamma_m^{\mathbb Q}(\widehat G))\cdot
 I(\widehat G/\gamma_m^{\mathbb Q}(\widehat G))^n}
 {H_2(\gamma_m^{\mathbb Q}(\widehat G))\cdot
 I(\widehat G/\gamma_m^{\mathbb Q}(\widehat G))^{n+1}}
 \text{ is finitely generated},\qquad n\ge0.
\]
The corresponding quotients for $H$ are isomorphic.
Hence the same obstructions vanish.
Theorem~\ref{pc:bound} leaves only finite stages and stages $\omega+n$,
so the lengths agree.
\end{proof}

\section{Unbounded lengths for metabelian groups}
\label{sec:unbounded-lengths}

In this section we prove the following theorem.

\begin{theorem}\label{thm:unbounded-lengths}
For every countable ordinal $\beta$, there is a countable metabelian
group $G$ whose localization map is injective and for which
$\ell_{H\mathbb Z}(G)>\omega+\beta$.
\end{theorem}

We construct a rational module with prescribed transfinite images.
A formal power series construction embeds its semidirect product
in a local group. The same construction will be used in
Section~\ref{sec:two-generated-solvable}.
For an endomorphism $s$ of a rational vector space $B$, write
\[
\begin{aligned}
 s^0B&=B,\qquad s^{\alpha+1}B=s(s^\alpha B),\\
 s^\lambda B&=\bigcap_{\alpha<\lambda}s^\alpha B,
 \qquad\lambda\text{ a limit ordinal}.
\end{aligned}
\]

\begin{lemma}\label{lem:prescribed-module-length}
For every countable ordinal $\lambda$, there is a countable rational
vector space $B$ with a locally nilpotent endomorphism $s$ such that
$s^\lambda B\ne0$ and $s^{\lambda+1}B=0$.
\end{lemma}

\begin{proof}
Take a basis $e_\tau$ indexed by the finite strictly decreasing
sequences of ordinals starting with $\lambda$, including $(\lambda)$.
Set
\[
 se_{(\lambda)}=0,\qquad
 se_{(\tau,\xi)}=e_\tau,\qquad \xi<\min\tau.
\]
There are countably many such sequences.
Since $s$ deletes the last entry, it is locally nilpotent.
We claim that
\[
 s^\alpha B=\bigoplus_{\min\tau\ge\alpha}\mathbb Q e_\tau.
\]
This holds for $\alpha=0$.
Applying $s$ to the indicated span gives precisely the basis vectors
with $\min\tau>\alpha$: each has preimage $e_{(\tau,\alpha)}$.
At a limit ordinal, intersect the spans of the indicated subsets
of the same basis.
This proves the claim by transfinite induction.
In particular,
\[
 s^\lambda B=\mathbb Q e_{(\lambda)}\ne0,\qquad s^{\lambda+1}B=0.\qedhere
\]
\end{proof}

\Needspace{12\baselineskip}
\begin{lemma}\label{lem:unbounded-local-embedding}
Let $s$ be an endomorphism of a rational vector space $B$ such that
$1+s$ is invertible and $s^\lambda B=0$ for some ordinal $\lambda$.
Set
\[
 M=B[[y]]/(y-s)B[[y]],
\]
where $s$ acts coefficientwise.
Constant series embed $B$ in $M$.
Suppose
\[
 1\longrightarrow M\longrightarrow E\longrightarrow K\longrightarrow1
\]
is an extension with $K$ $H\mathbb Z$-local, and there is a homomorphism
$d\colon E\to\mathbb Z$ such that
\[
 gmg^{-1}=(1+s)^{d(g)}m,\qquad g\in E,\quad m\in M.
\]
Then $E$ is $H\mathbb Z$-local.
In particular, $B\rtimes_{1+s}\langle t\rangle$ embeds in the
$H\mathbb Z$-local group $M\rtimes_{1+s}\langle t\rangle$.
\end{lemma}

\begin{proof}
If a constant $b\in B$ represents zero in $M$, then
\[
 b=(y-s)\sum_{n\ge0}c_ny^n
 \quad\Longrightarrow\quad
 b=-sc_0,\qquad c_n=sc_{n+1},\qquad n\ge0.
\]
Initially all $c_n$ lie in $s^0B$.
If they lie in $s^\alpha B$, the relations put them in
$s^{\alpha+1}B$; at a limit, take intersections.
Hence all $c_n$ lie in $s^\lambda B=0$, so $b=0$.

For locality, use the equation criterion
\cite[Theorem~0.1 and Definition~1.1]{dfos}: every balanced system
$z_i=w_i(z)$ must have a unique solution.
Here each unknown has exponent sum zero in every word $w_i$,
and the system may be infinite.
Its image in $K$ has a unique solution.
Choose lifts $\widehat z_i\in E$ and write $z_i=m_i\widehat z_i$,
with $m_i\in M$.
Since the images solve the system in $K$, each element
$w_i(\widehat z)\widehat z_i^{-1}$ lies in $M$.

Since $M$ is abelian, each occurrence of $z_j^{\pm1}$ contributes
a signed conjugate of $m_j$ to the kernel coordinate.
The resulting coefficients are Laurent polynomials in $1+s$.
Replacing $1+s$ by $1$ gives the exponent sum, which is zero.
Every coefficient is therefore divisible by $s$.
The kernel coordinates therefore satisfy the linear system
\[
 (I-sT)(m_i)=\bigl(w_i(\widehat z)\widehat z_i^{-1}\bigr)
\]
for a matrix $T$ over $\mathbb Q[s,(1+s)^{-1}]$.
Every row has finite support because each word is finite.

On the product of copies of $B[[y]]$, the matrix $I-yT$ has inverse
\[
 (I-yT)^{-1}=\sum_{n\ge0}y^nT^n.
\]
The entries of $T$ act coefficientwise, and every power $T^n$ is
row-finite. Only finitely many powers contribute to each coefficient,
so this inverse is well defined even for an infinite system.
Both operators commute with $y-s$ and therefore descend to inverse
operators on the product of copies of $M$.
Since $y=s$ in $M$, this proves that $I-sT$ is invertible.
The lifted system has exactly one solution.

Finally, apply this result to $M\rtimes_{1+s}\langle t\rangle$.
Its quotient $\langle t\rangle$ is abelian and hence $H\mathbb Z$-local,
and the constant-series injection gives the asserted embedding.
\end{proof}

\begin{proof}[Proof of Theorem~\ref{thm:unbounded-lengths}]
Apply Lemma~\ref{lem:prescribed-module-length} with $\lambda=\omega+\beta$.
Local nilpotence makes $1+s$ invertible by a finite geometric series
on each vector.
Set $G=B\rtimes_{1+s}\langle t\rangle$.
This group is countable and metabelian.
Both $1+s$ and its inverse preserve every $s^\alpha B$, so
\[
 [s^\alpha B,G]=s^{\alpha+1}B,
\]
and transfinite induction gives
\[
\begin{aligned}
 \gamma_n(G)&=s^{n-1}B,\qquad 2\le n<\omega,\\
 \gamma_{\omega+\alpha}(G)&=s^{\omega+\alpha}B,\qquad\alpha\ge0.
\end{aligned}
\]
In particular, $\gamma_{\omega+\beta}(G)\ne1$.

By Lemma~\ref{lem:unbounded-local-embedding}, $G$ embeds in a local group.
The embedding factors through $G\to LG$, so the localization map is
injective.
It sends $\gamma_{\omega+\beta}(G)\ne1$ into
$\gamma_{\omega+\beta}(LG)$, giving
$\ell_{H\mathbb Z}(G)>\omega+\beta$.
\end{proof}

\section{Unbounded lengths for finitely generated solvable groups}
\label{sec:two-generated-solvable}

In this section we prove the following theorem.

\begin{theorem}\label{thm:two-generated-solvable}
For every countable ordinal $\beta$, there is a torsion-free
two-generated group $G$ of derived length three such that
\[
 G/G''\cong\mathbb Z\wr\mathbb Z,\qquad
 \gamma_{\omega+\beta}(G)\ne1,\qquad
 \gamma_{\omega+\beta+1}(G)=1.
\]
Its second derived subgroup is a nonzero rational vector space.
The localization map $G\to LG$ is injective, and
\[
 \ell_{H\mathbb Z}(G)>\omega+\beta.
\]
\end{theorem}

We use the module of Lemma~\ref{lem:prescribed-module-length} and
the local extensions of Lemma~\ref{lem:unbounded-local-embedding}.
An alternating form will make this module the second derived
subgroup of a two-generated group.

\subsection{An equivariant alternating form}

Fix a countable ordinal $\beta$.
Choose $B$ and $s$ from Lemma~\ref{lem:prescribed-module-length} with
$\lambda=\beta$, so that
\[
 s^\beta B\ne0,\qquad s^{\beta+1}B=0.
\]
Local nilpotence makes $1+s$ invertible.
For the rest of the section, set
\[
 M=B[[y]]/(y-s)B[[y]].
\]
Lemma~\ref{lem:unbounded-local-embedding} identifies $B$ with its
constant-series image in $M$.

\begin{lemma}\label{fg:alternating-form}
For every sequence $c_1,c_2,\ldots$ in $B$, there is an alternating
biadditive map
\[
 b\colon\mathbb Z[[x]]\times\mathbb Z[[x]]\longrightarrow M
\]
such that
\begin{equation}\label{fg:form-properties}
\begin{aligned}
 b((1+x)u,(1+x)v)&=(1+s)b(u,v),\\
 b(1,(1+x)^n)&=c_n,\qquad n\ge1.
\end{aligned}
\end{equation}
\end{lemma}

\begin{proof}
The Laurent powers $(1+x)^n$, $n\in\mathbb Z$, are linearly
independent over $\mathbb Q$: multiplying a finite relation by
a power of $1+x$ gives a polynomial relation.
We can therefore choose a rational linear map
$\kappa\colon\mathbb Q[[x]]\to B$ with
\[
 \kappa((1+x)^n)=
 \begin{cases}
 -c_n,&n>0,\\
 0,&n\le0.
 \end{cases}
\]
Apply $\kappa$ coefficientwise in $y$ on
$\mathbb Q[[x,y]]=\mathbb Q[[x]][[y]]$, and set
\[
 b(u,v)=\left[\kappa\left(
 u(x)v\!\left(\frac{y-x}{1+x}\right)
 -v(x)u\!\left(\frac{y-x}{1+x}\right)
 \right)\right],
\]
where brackets denote the class in $M$.
The substitution is defined because $(y-x)/(1+x)$ belongs to
the ideal $(x,y)$.
Alternation and biadditivity follow directly from the formula.

Multiplying both arguments by $1+x$ multiplies the expression
inside $\kappa$ by
\[
 (1+x)\left(1+\frac{y-x}{1+x}\right)=1+y.
\]
Coefficientwise application of $\kappa$ commutes with multiplication by $1+y$.
Passing to $M$ replaces $y$ by $s$, proving the first identity.
For the second,
\begin{align*}
 b(1,(1+x)^n)
 &=\left[\kappa\bigl((1+y)^n(1+x)^{-n}-(1+x)^n\bigr)\right]\\
 &=c_n,\qquad n\ge1.\qedhere
\end{align*}
\end{proof}

Enumerate all elements of $B$ as $b_1,b_2,\ldots$ and choose
\[
 c_{3j}=b_j,\qquad c_{3j-1}=c_{3j-2}=0,\qquad j\ge1.
\]
Take $b$ from Lemma~\ref{fg:alternating-form}.
Since multiplication by $1+x$ and by $1+s$ is invertible,
\eqref{fg:form-properties} gives
\begin{equation}\label{fg:laurent-values}
 b((1+x)^i,(1+x)^j)=(1+s)^i c_{j-i},
 \qquad i,j\in\mathbb Z,\quad i<j.
\end{equation}
In particular, its values on pairs of Laurent powers lie in $B$.

\subsection{The group and its lower central series}

\begin{proof}[Proof of Theorem~\ref{thm:two-generated-solvable}]
Equip $M\times\mathbb Z[[x]]$ with the product
\begin{equation}\label{fg:class-two-product}
 (m,u)(m',v)=\bigl(m+m'+\tfrac12 b(u,v),\,u+v\bigr).
\end{equation}
Biadditivity makes $\frac12b$ a $2$-cocycle, so this is a central
extension of $\mathbb Z[[x]]$ by $M$.
Its commutator is
\[
 [(m,u),(m',v)]=(b(u,v),0).
\]
Since $(m,u)^n=(nm,nu)$, this group is torsion-free.
The first identity in~\eqref{fg:form-properties} makes
$(m,u)\mapsto((1+s)m,(1+x)u)$ an automorphism.
Let $E$ be the semidirect product by $\langle t\rangle$ with this action.
It is torsion-free because its kernel and infinite cyclic quotient are
torsion-free.

The quotient by $M$ is an inverse limit of nilpotent groups:
\[
 E/M=\mathbb Z[[x]]\rtimes_{1+x}\langle t\rangle
 =\varprojlim_{n\ge1}
 \bigl((\mathbb Z[x]/(x^n))\rtimes_{1+x}\langle t\rangle\bigr).
\]
It is therefore $H\mathbb Z$-local
\cite[Examples~1.7(iv),(vi)]{dfos}.
Conjugation on $M$ is the power of $1+s$ given by the projection
$d\colon E\to\mathbb Z$.
Lemma~\ref{lem:unbounded-local-embedding} now proves that $E$ is
$H\mathbb Z$-local.

Set $a=(0,1)$ and $G=\langle a,t\rangle\subset E$.
By~\eqref{fg:laurent-values}, the product~\eqref{fg:class-two-product}
and the action preserve $B\times\mathbb Z[x,(1+x)^{-1}]$.
The conjugates of $a$ project to the Laurent powers $(1+x)^n$.
Thus projection gives an epimorphism
\[
 G\longrightarrow
 \mathbb Z[x,(1+x)^{-1}]\rtimes_{1+x}\langle t\rangle
 \cong\mathbb Z\wr\mathbb Z
\]
whose kernel is contained in $B$.
The quotient is metabelian, so
\[
 G''\subseteq\Ker(G\to\mathbb Z\wr\mathbb Z)\subseteq B.
\]

Put $g=tat^{-1}a^{-1}\in G'$.
Since $c_1=0$, we have $g=(0,x)$.
For $n=3j+1$, the choice of the $c_n$ gives
$c_n=c_{n+1}=0$ and $c_{n-1}=b_j$.
Expand $x=(1+x)-1$ in the form and use~\eqref{fg:laurent-values}:
\[
\begin{aligned}
 [g,t^ngt^{-n}]
 &=(b(x,(1+x)^nx),0)\\
 &=\bigl((2+s)c_n-(1+s)c_{n-1}-c_{n+1},0\bigr)\\
 &=\bigl(-(1+s)b_j,0\bigr),\qquad j\ge1.
\end{aligned}
\]
These are commutators of elements of $G'$.
Their values exhaust $B$, because the $b_j$ enumerate all of $B$
and $1+s$ is invertible.
Consequently,
\begin{equation}\label{fg:derived-subgroups}
 G''=B\ne0,\qquad G'''=1,\qquad
 G/G''\cong\mathbb Z\wr\mathbb Z.
\end{equation}

A finitely generated nilpotent group contains no nonzero divisible
abelian subgroup. Hence the image of $B$ in every $G/\gamma_n(G)$ is
zero, and $B\subseteq\gamma_\omega(G)$.

For the reverse inclusion, use the quotient
$G/B\cong\mathbb Z\wr\mathbb Z$ in~\eqref{fg:derived-subgroups}.
Commutation with $t$ multiplies the base by $x$, so
\[
 \gamma_{n+1}(\mathbb Z\wr\mathbb Z)
 =x^n\mathbb Z[x,(1+x)^{-1}],\qquad n\ge1.
\]
The intersection is zero, since the base embeds in $\mathbb Z[[x]]$.
Thus $G/B$ is residually nilpotent and $\gamma_\omega(G)=B$.

The generator $a$ centralizes $B$, and $t$ acts by $1+s$.
Thus $[s^\alpha B,G]=s^{\alpha+1}B$.
Starting from $\gamma_\omega(G)=B$, the transfinite induction used
in the proof of Theorem~\ref{thm:unbounded-lengths} gives
\begin{equation*}
 \gamma_{\omega+\alpha}(G)=s^\alpha B,\qquad\alpha\ge0.
\end{equation*}
The choice of $B$ gives the asserted nonvanishing and vanishing.

Finally, $G\hookrightarrow E$ factors through $G\to LG$, as in the
proof of Theorem~\ref{thm:unbounded-lengths}.
Thus the localization map is injective.
Functoriality of the lower central series sends the nonzero subgroup
$\gamma_{\omega+\beta}(G)$ into $\gamma_{\omega+\beta}(LG)$,
which proves the length bound.
\end{proof}

\appendix
\section{Topological applications}\label{sec:topological-applications}

\subsection{Realization by closed spin four-manifolds}

The next proposition constructs a closed spin $4$-manifold with a
given finitely presented fundamental group.
Write $Q_X$ for the intersection form on
$H_2(X)/\operatorname{tors}$ and $\mathcal H$ for the hyperbolic plane
with matrix $\left(\begin{smallmatrix}0&1\\1&0\end{smallmatrix}\right)$.

\begin{proposition}\label{top:realization}
Suppose a group $G$ has a presentation with $g$ generators and $k$ relators.
Put $h=k-g+\operatorname{rank}G_{\mathrm{ab}}$.
There is a closed oriented smooth spin $4$-manifold $X$ with
$\pi_1X=G$ and
\[
 H_1(X)=G_{\mathrm{ab}},\qquad
 H_2(X)\cong\mathbb Z^{2h}\oplus\operatorname{tors}G_{\mathrm{ab}},\qquad
 H_3(X)\cong\mathbb Z^{\operatorname{rank}G_{\mathrm{ab}}}.
\]
Moreover $Q_X\cong\mathcal H^{\oplus h}$, and the classifying map
$X\to BG$ sends $[X]$ to zero in $H_4(G)$.
\end{proposition}

\begin{proof}
Attach $g$ one-handles to a $5$-ball.
Represent the relators by disjoint embedded circles in its boundary
and attach $k$ two-handles.
Choose their normal framings so that a spin structure extends.
The two choices differ by the generator of $\pi_1(SO(3))=\mathbb Z/2$
and induce the two spin structures on the attaching circle.
Let $B$ be the resulting $5$-manifold and set $X=\partial B$.

The manifold $B$ has the homotopy type of the presentation complex.
Thus $\pi_1B=G$ and $H_2(B)\cong\mathbb Z^h$.
The dual handles relative to $X$ have indices at least three, so
$\pi_1X\cong\pi_1B$.
The classifying map extends over $B$, so the image of
$[X]=\partial[B,X]$ in $H_4(G)$ is zero.

Poincar\'e--Lefschetz duality and the exact sequence of $(B,X)$ give
\[
 0\longrightarrow H^2(B)\longrightarrow H_2(X)
 \longrightarrow H_2(B)\longrightarrow0.
\]
The universal coefficient theorem gives
$H^2(B)\cong\mathbb Z^h\oplus\operatorname{tors}G_{\mathrm{ab}}$.
The sequence splits because $H_2(B)$ is free.
This computes $H_2(X)$, while duality gives
$H_3(X)\cong H^1(X)\cong\mathbb Z^{\operatorname{rank}G_{\mathrm{ab}}}$.

Under Poincar\'e duality on $X$, the left map is restriction
$H^2(B)\to H^2(X)$.
Its image on the free quotient is primitive of rank $h$, because
its cokernel $H_2(B)$ is free.
Cup products of restricted classes vanish since $H^4(B)=0$,
so this summand is isotropic.
The form $Q_X$ is unimodular and is even since $X$ is
spin~\cite[Corollary~5.7.6]{gompf-stipsicz}.
Thus $Q_X$ is an even unimodular metabolic form.
An even unimodular form with a primitive isotropic summand of half its
rank is hyperbolic, so $Q_X\cong\mathcal H^{\oplus h}$.
\end{proof}

\subsection{The groups and their completions}

For a torsion-free abelian group $B$, consider the group
$N(B)=B\times\Lambda^2_{\mathbb Z}B$ with the multiplication
\[
 (x,z)(y,w)=(x+y,z+w+x\wedge y).
\]
Its commutator pairing is $2x\wedge y$.
Let $D$ be free abelian of finite rank and $J$ a nilpotent endomorphism.
The generator $t$ acts on $N(D)$ by $(-(1+J),\Lambda^2(1+J))$.
For a direct summand $R\subseteq\Lambda^2_{\mathbb Z}D$ fixed
pointwise by $t$, set
\[
 G_R=(N(D)/R)\rtimes\langle t\rangle,
\]
placing $R$ in the central coordinate.

Put $V=D\otimes\mathbb Z_2$.
The canonical map
\[
 \mu\colon\Lambda^2_{\mathbb Z}V\twoheadrightarrow
 \Lambda^2_{\mathbb Z_2}V
\]
identifies the copies of $\Lambda^2_{\mathbb Z}D$ in these groups.
Set $T_R=\mu^{-1}(\mathbb Z_2R)$, and write $U=t-1$ for the induced
action on the exterior squares.
Consider the group $N_c(V)=V\times\Lambda^2_{\mathbb Z_2}V$ with the same
multiplication.

\begin{proposition}\label{top:completions}
With this notation,
\begin{equation}\label{top:completed-groups}
 \widehat G_R\cong(N_c(V)/\mathbb Z_2R)\rtimes\langle t\rangle,
 \qquad
 \mathbb Z_\infty G_R\cong(N_c(V)/R)\rtimes\langle t\rangle.
\end{equation}
The localization is $LG_R\cong(N(V)/R)\rtimes\langle t\rangle$, and
\begin{equation}\label{top:tower-stages}
 L_{\omega+n}G_R\cong
 \bigl(N(V)/(R+U^nT_R)\bigr)\rtimes\langle t\rangle,
 \qquad n\ge0.
\end{equation}
\end{proposition}

\begin{proof}
\emph{Pronilpotent completion.}
In a nilpotent quotient of $G_R$, some power of $t-1$ annihilates
the abelianization of the image of $N(D)/R$.
The abelianization of $N(D)/R$ maps onto $D$ with finite elementary
$2$-group kernel, and $D/(2+J)^jD$ is a finite $2$-group for $j\ge1$.
The image of the fiber is nilpotent with finite $2$-group
abelianization, and is therefore a finite $2$-group.

Conversely, reduce both coordinates modulo $2^s$ in $D$ and
$\Lambda^2_{\mathbb Z}D/R$.
The resulting fiber is a finite $2$-group.
The action of $t$ has $2$-power order because it is unipotent modulo $2$.
Some $2$-power of $t$ is therefore central, and the quotient by this
power is a finite $2$-group.
The semidirect product is consequently nilpotent.
These reductions are cofinal on the fiber: any image of exponent
dividing $2^s$ kills every
$(2^sx,2^sz)=(x,z)^{2^s}$.
Taking limits proves the first formula in~\eqref{top:completed-groups}.

\emph{The homology comparison.}
For $R=0$, we show that $G_0\to N(V)\rtimes\langle t\rangle$ is an
$H\mathbb Z$-map.
For $B=D,V$, consider the central extension
\[
 1\longrightarrow\Lambda^2_{\mathbb Z}B
 \longrightarrow N(B)\longrightarrow B\longrightarrow1.
\]
With coefficients in $\mathbb Z[1/2]$, this is a stem extension and
its transgression is the isomorphism $\pm2\,\mathrm{id}$ on
$\Lambda^2_{\mathbb Z}B\otimes\mathbb Z[1/2]$.
The stem-extension exact sequence~\eqref{prelim:stem-sequence} becomes
\[
\begin{multlined}
 (B\otimes_{\mathbb Z}\Lambda^2_{\mathbb Z}B)
 \otimes_{\mathbb Z}\mathbb Z[1/2]
 \longrightarrow H_2(N(B);\mathbb Z[1/2])\\
 \longrightarrow\Lambda^2_{\mathbb Z}B\otimes\mathbb Z[1/2]
 \xrightarrow{\ \pm2\ }
 \Lambda^2_{\mathbb Z}B\otimes\mathbb Z[1/2]\longrightarrow0.
\end{multlined}
\]
It therefore exhibits $H_2(N(B);\mathbb Z[1/2])$ as a quotient of
$(B\otimes_{\mathbb Z}\Lambda^2_{\mathbb Z}B)\otimes\mathbb Z[1/2]$.
Since $1+J$ is unipotent, $t+1$ is nilpotent on this module and on
$H_1(N(B);\mathbb Z[1/2])=B\otimes\mathbb Z[1/2]$.
Thus $t-1=-2+(t+1)$ has a finite geometric-series inverse over
$\mathbb Z[1/2]$.
The invariants and coinvariants of these homology groups vanish.
The spectral sequence over $\langle t\rangle$ has only columns zero
and one, and therefore gives
\[
\begin{aligned}
 H_2(N(B)\rtimes\langle t\rangle;\mathbb Z[1/2])&=0,\\
 H_1(N(B)\rtimes\langle t\rangle;\mathbb Z[1/2])&\cong\mathbb Z[1/2],
\end{aligned}
\]
with the second isomorphism induced by projection to
$\langle t\rangle$.

The maps $D\to V$ and
$\Lambda^2_{\mathbb Z}D\to\Lambda^2_{\mathbb Z}V$ are homology
isomorphisms over $\mathbb F_2$.
For a torsion-free abelian group $A$, passage to filtered colimits gives
$H_*(A;\mathbb F_2)\cong\Lambda^*_{\mathbb F_2}(A/2A)$.
All four groups are torsion-free abelian, and their reductions modulo $2$
agree. Hence the two kernel comparisons are mod-$2$ homology equivalences.
Comparing the spectral sequences first for $N(B)$ and then over
$\langle t\rangle$ gives the same conclusion for $G_0\to
N(V)\rtimes\langle t\rangle$.
The relative Bockstein sequence then shows that multiplication by $2$
is an isomorphism on its integral relative homology groups.
These groups equal their tensor products with $\mathbb Z[1/2]$, which vanish
through degree two by the preceding calculation.
Thus the comparison is an $H\mathbb Z$-map.

\emph{Integral Bousfield--Kan completion.}
Since $G_0$ is polycyclic, $H_1(G_0)$ and $H_2(G_0)$ are
finitely generated.
The calculation over $\mathbb Z[1/2]$ shows that $H_2(G_0)$ is finite.
Since $R$ is central in $G_0$, its relative completion is $R$.
Corollary~3.11 of~\cite{im2021-completion} therefore gives the exact sequence
\[
 R\longrightarrow\widehat{G_0}\longrightarrow
 \mathbb Z_\infty G_R\longrightarrow1.
\]
The formula for $\widehat{G_0}$, obtained by taking $R=0$ above,
proves the second formula in~\eqref{top:completed-groups}.

\emph{Localization and the tower.}
The models above give an exact sequence
\[
 1\longrightarrow T_R/R\longrightarrow
 (N(V)/R)\rtimes\langle t\rangle
 \longrightarrow\widehat G_R\longrightarrow1.
\]
The fiber acts trivially on the kernel, and $t-1$ acts by $U$.
The operator $U$ is nilpotent, since it is induced by
$(1+J)\otimes(1+J)-1$.
Its powers therefore filter the kernel by central factors.
Pronilpotent groups and central extensions of local groups are
$H\mathbb Z$-local~\cite[Examples~1.7(iv)--(vi)]{dfos}.
Thus the middle group is local for every $R$.

For $R=0$, the homology comparison identifies
$LG_0=N(V)\rtimes\langle t\rangle$.
For general $R$, pull back a map from $G_R$ to a local group along
$G_0\to G_R$.
It extends uniquely to $LG_0$ and kills $R$.
Hence $LG_R=LG_0/R$, as asserted.
Its kernel over $L_\omega G_R=\widehat G_R$ is $T_R/R$.
Successive commutation with $t$ gives
\[
 \gamma_{\omega+n}(LG_R)=(R+U^nT_R)/R,\qquad n\ge0.
\]
Quotienting proves~\eqref{top:tower-stages}.
\end{proof}

\subsection{Proof of Theorem~\ref{top:main}}

\begin{proof}[Proof of Theorem~\ref{top:main}]
Fix $d\ge1$ and give $D$ the basis
\[
 x;\qquad y_1,\ldots,y_d;\qquad z_1,\ldots,z_{d+1}.
\]
Define $J_m$ by
\[
\begin{aligned}
 &J_mx=J_my_1=J_mz_1=0,\qquad J_mz_2=mz_1,\\
 &J_my_j=y_{j-1},\qquad 2\le j\le d,\\
 &J_mz_j=z_{j-1},\qquad 3\le j\le d+1.
\end{aligned}
\]
Put $U_m=\Lambda^2(1+J_m)-1$ and
\begin{equation}\label{top:relations}
 R=\mathbb Z(x\wedge y_1)\oplus\mathbb Z(y_1\wedge z_1)
 \oplus\mathbb Z(z_1\wedge z_2).
\end{equation}
These exterior basis vectors are fixed by $t$.
Set $G_{d,m}=(N(D)/R)\rtimes_{-(1+J_m)}\langle t\rangle$.
Its fiber is finitely generated torsion-free nilpotent, so $G_{d,m}$
is torsion-free polycyclic.
Choose a presentation of this common fiber, adjoin $t$, and add one
conjugation relation for each fiber generator.
The numbers of generators and relators are independent of $m$.
Let $X_{d,m}$ be the manifold supplied by
Proposition~\ref{top:realization}.

\emph{Agreement before $\omega+d$.}
Fix parameters $r,s$.
Since $s/r\equiv1\pmod8$ in $\mathbb Z_2$, choose
$q\in\mathbb Z_2^\times$ with $q^2=s/r$.
Let $P_q$ multiply $x,z_1$ by $q$ and all other basis vectors of
$V$ by $q^{-1}$.
Then $P_qJ_r=J_sP_q$.
Its exterior square over $\mathbb Z_2$ fixes $R$ pointwise, since the
two factors are scaled by $q$ and $q^{-1}$.
Formula~\eqref{top:completed-groups} identifies both completions.

Although $\Lambda^2_{\mathbb Z_2}P_q$ fixes $R$, the ordinary exterior
square $\Lambda^2_{\mathbb Z}P_q$ need not do so. We next show that its
failure to preserve $R$ is absorbed by $U_s^{d-1}T_R$.
The map $\Lambda^2_{\mathbb Z}P_q$ preserves $T_R$ and intertwines
$U_r$ with $U_s$.
For $m=r,s$, direct computation gives
\[
\begin{aligned}
 U_m^{d-1}(x\wedge y_d)&=x\wedge y_1,\\
 U_m^{d-1}(y_d\wedge z_1)&=y_1\wedge z_1,\\
 U_m^{d-1}(z_1\wedge z_{d+1})&=z_1\wedge z_2.
\end{aligned}
\]
In these $d-1$ steps the moving index decreases by one, with
coefficient one.
Write $r_1,r_2,r_3$ for the basis of $R$ in~\eqref{top:relations}, and
$w_1=x\wedge y_d$, $w_2=y_d\wedge z_1$, $w_3=z_1\wedge z_{d+1}$
for the displayed preimages. The map $\Lambda^2_{\mathbb Z_2}P_q$ fixes
their images under $\mu$. Intertwining gives
\[
 (\Lambda^2_{\mathbb Z}P_q-1)r_i
 =U_s^{d-1}(\Lambda^2_{\mathbb Z}P_q\,w_i-w_i),
 \qquad 1\le i\le3.
\]
The parenthesized differences lie in $\Ker\mu$, so
\[
 (\Lambda^2_{\mathbb Z}P_q-1)R
 \subseteq U_s^{d-1}\Ker\mu\subseteq U_s^{d-1}T_R.
\]
Since $\Lambda^2_{\mathbb Z}P_q$ also preserves $T_R$, these
inclusions and the same argument for $P_q^{-1}$ give
\[
 (\Lambda^2_{\mathbb Z}P_q)(R+U_r^nT_R)=R+U_s^nT_R,
 \qquad 0\le n<d.
\]
By~\eqref{top:tower-stages}, these are compatible isomorphisms of
the stages from $\omega$ through $\omega+d-1$.
Quotienting the common $\omega$-stage gives the finite stages and
in particular the common abelianization.
Proposition~\ref{top:realization} now gives the required homology
groups and intersection forms.

If $s/r$ is a rational square, we may choose $q\in\mathbb Q$.
Since $q,q^{-1}\in\mathbb Z_{(2)}$ and $\mathbb Z_2$ is a
$\mathbb Z_{(2)}$-module, these scalars may be moved between the tensor
factors. Thus
\[
 q\otimes q^{-1}=1\otimes1
 \quad\text{in }\mathbb Z_2\otimes_{\mathbb Z}\mathbb Z_2.
\]
Thus $\Lambda^2_{\mathbb Z}P_q$ fixes $R$ pointwise in
$\Lambda^2_{\mathbb Z}V$.
Formula~\eqref{top:tower-stages} gives an isomorphism at $\omega+d$
as well. This proves sufficiency of the square-class condition.

\emph{Necessity at $\omega+d$.}
Let $F_m$ be the fiber over $\langle t\rangle$ in
$L_{\omega+d}G_{d,m}$.
This stage and $G_{d,m}$ have the same abelianization.
The abelianization of $N(D)/R$ maps onto $D$ with finite kernel,
and $D/(2+J_m)D$ is finite. Thus the abelianization of the stage modulo
torsion is infinite cyclic, with its canonical map given by projection
to $\langle t\rangle$. The fiber $F_m$ is the kernel of this canonical
map, and is therefore characteristic.

Since $[F_m,F_m]$ is the image of $2\Lambda^2_{\mathbb Z}V$,
abelianization gives
\[
 0\longrightarrow
 \frac{\Lambda^2_{\mathbb Z}V}{R+U_m^dT_R+2\Lambda^2_{\mathbb Z}V}
 \longrightarrow H_1(F_m)\longrightarrow V\longrightarrow0.
\]
The kernel is annihilated by $2$, and $V$ is torsion-free.
Thus the projection identifies $H_1(F_m)/\operatorname{tors}$ with $V$.
The kernel $C_m$ of the canonical quotient $F_m\to V$ is the central
coordinate. The five-term homology sequence of this central extension is
\[
 H_2(F_m)\longrightarrow H_2(V)\xrightarrow{\tau_m}C_m
 \longrightarrow H_1(F_m)\longrightarrow V\longrightarrow0.
\]
Under the natural identification $H_2(V)\cong\Lambda^2_{\mathbb Z}V$,
the transgression $\tau_m$ is multiplication by $\pm2$ in the central
coordinate. Hence
\[
\begin{aligned}
 K_m&\vcentcolon=\im\bigl(H_2(F_m)\to H_2(V)\bigr)\\
 &=\{z\in\Lambda^2_{\mathbb Z}V\mid 2z\in R+U_m^dT_R\}.
\end{aligned}
\]
Since $U_m\mathbb Z_2R=0$, we have $\mu(U_m^dT_R)=0$.
For every $z\in K_m$,
$2\mu(z)\in R\cap2\Lambda^2_{\mathbb Z_2}V=2R$, hence $\mu(z)\in R$.
Conversely, $R\subseteq K_m$. Thus the integral lattice $R$ is recovered
from the homology of the canonical quotient $F_m\to V$ by
\[
 R=\mu(K_m)=\mu\!\left(\im\bigl(H_2(F_m)\to H_2(V)\bigr)\right).
\]

An isomorphism between the two stages induces an additive
automorphism $P$ of the canonical quotient $V$.
It preserves every $2^jV$, so it is continuous and
$\mathbb Z_2$-linear.
Naturality of conjugation gives
\[
 P(1+J_r)=(1+J_s)^\varepsilon P,
 \qquad \varepsilon=\pm1.
\]
The sign is the action on the infinite cyclic quotient.
A different lift of $t^\varepsilon$ acts by an inner automorphism
of the fiber, which is trivial on $V$.
By naturality of the five-term exact sequence, the induced map
$H_2(P)=\Lambda^2_{\mathbb Z}P$ carries $K_r$ onto $K_s$.
Since $\mu$ commutes with the exterior squares of $P$, the preceding
calculation gives an equality of integral lattices:
\[
 (\Lambda^2_{\mathbb Z_2}P)R=R.
\]

The intertwining relation preserves $\Ker J_m$ and the line
$J_m^dV=\mathbb Z_2z_1$.
Here $(1+J_s)^\varepsilon-1$ is $J_s$ times an invertible polynomial in
$J_s$, and $m$ is odd.
Thus $Pz_1=gz_1$ for a unit $g$.
Preservation of $y_1\wedge z_1\in R$ forces the $x$ coefficient of $Py_1$
to be zero.
For units $a,e,g\in\mathbb Z_2^\times$, we therefore have
\[
\begin{aligned}
 Px&\equiv ax\pmod{\mathbb Z_2y_1+\mathbb Z_2z_1},\\
 Py_1&\equiv ey_1\pmod{\mathbb Z_2z_1},\\
 Pz_1&=gz_1.
\end{aligned}
\]
On $\Ker J_s^2$, the identity $(1+J_s)^\varepsilon=1+\varepsilon J_s$
holds.
Applying the intertwining relation to $z_2$ gives
\[
 Pz_2\equiv(\varepsilon rg/s)z_2\pmod{\Ker J_s}.
\]
In the integral basis~\eqref{top:relations}, the induced automorphism
of $R$ has matrix
\[
 \begin{pmatrix}
 ae&0&0\\
 *&eg&*\\
 0&0&\varepsilon rg^2/s
 \end{pmatrix}\in\operatorname{GL}_3(\mathbb Z).
\]
Its diagonal entries are integers with product $\pm1$.
Hence
\[
 ae=\pm1,\qquad eg=\pm1,\qquad a^2=g^2=\pm s/r.
\]

It remains to show that $a$ is rational.
Since $x\wedge y_1\in R\subseteq K_r$,
we have $2(\Lambda^2_{\mathbb Z}P)(x\wedge y_1)\in R+U_s^dT_R$.
On the mixed summand of the first two blocks, $U_s^d=0$, since
these blocks have lengths $1,d$.
Projection to the $x\wedge y_1$ coordinate gives
\[
 2a\otimes e\in\mathbb Z(1\otimes1)
 \subseteq\mathbb Z_2\otimes_{\mathbb Z}\mathbb Z_2.
\]
Tensor with $\mathbb Q$ and project the first factor to
$\mathbb Q_2/\mathbb Q$. This gives
\[
 (a+\mathbb Q)\otimes e=0
 \quad\text{in }(\mathbb Q_2/\mathbb Q)\otimes_{\mathbb Q}\mathbb Q_2.
\]
Since $e\ne0$, we have $a\in\mathbb Q$.
The parameters are positive; therefore $s/r=a^2$.
\end{proof}

\subsection{Two four-dimensional examples}

For $d=1$, the only nonzero value of $J_m$ is $J_mz_2=mz_1$.
The fiber has four noncentral generators $x,y_1,z_1,z_2$ and three
central generators $x\wedge z_1$, $x\wedge z_2$, $y_1\wedge z_2$.
A presentation of $G_{1,m}$ has eight generators and $28$ relators:
six prescribe the commutators of $x,y_1,z_1,z_2$, fifteen make the
three central generators central, and seven prescribe conjugation by $t$.
In the abelianization, the central generators have exponent two.
Conjugation sends $x\wedge z_2$ to $x\wedge z_2+m(x\wedge z_1)$,
so $x\wedge z_1=0$ because $m$ is odd.
On the vector generators it gives
\[
 2x=2y_1=2z_1=0,\qquad 2z_2=-mz_1.
\]
Thus the manifolds
$X_{1,1}$ and $X_{1,17}$ obtained from this presentation have
\[
\begin{aligned}
 H_1&\cong\mathbb Z\oplus(\mathbb Z/2)^4\oplus\mathbb Z/4,
 & H_3&\cong\mathbb Z,\\
 H_2&\cong\mathbb Z^{42}\oplus(\mathbb Z/2)^4\oplus\mathbb Z/4,
 & Q_X&\cong\mathcal H^{\oplus21}.
\end{aligned}
\]
Their integral Bousfield--Kan and pronilpotent completions agree.
Since $17$ is not a rational square, $L_{\omega+1}$ obstructs an
integral homology cobordism between them.

For $d=2$, the manifolds $X_{2,1}$ and $X_{2,17}$ have isomorphic
towers through $L_{\omega+1}$, whereas their $L_{\omega+2}$-quotients
are nonisomorphic.

\end{document}